\documentclass[10pt]{amsart}
\usepackage[T1]{fontenc}
\usepackage[utf8]{inputenc}
\usepackage[margin=1in]{geometry}
\usepackage{amsmath,amssymb,amsthm,mathtools,microtype}
\usepackage[hidelinks]{hyperref}
\newtheorem{theorem}{Theorem}[section]
\newtheorem{lemma}[theorem]{Lemma}
\newtheorem{proposition}[theorem]{Proposition}

\theoremstyle{definition}
\newtheorem{definition}[theorem]{Definition}
\theoremstyle{remark}
\newtheorem{remark}[theorem]{Remark}
\newcommand{\R}{\mathbb R}
\newcommand{\C}{\mathbb C}
\newcommand{\Q}{\mathbb Q}
\newcommand{\Z}{\mathbb Z}
\newcommand{\EE}{\mathbb E}
\newcommand{\one}{\mathbf 1}
\newcommand{\mm}{\mathsf m}
\newcommand{\DotSet}{\Lambda}
\newcommand{\cL}{\mathcal L}
\newcommand{\cO}{\mathcal O}
\newcommand{\cN}{\mathcal N}
\newcommand{\cD}{\mathcal D}
\newcommand{\cB}{\mathcal B}
\newcommand{\cS}{\mathcal S}
\newcommand{\cJ}{\mathcal J}
\newcommand{\fp}{\mathfrak p}
\DeclareMathOperator{\rank}{rank}
\DeclareMathOperator{\tr}{tr}
\DeclareMathOperator{\ord}{ord}
\DeclareMathOperator{\diag}{diag}
\DeclareMathOperator{\dist}{dist}
\DeclareMathOperator{\side}{side}
\allowdisplaybreaks[2]
\title[Dot products and the rank of directions]
{Distinct dot products and the multiplicative rank of directions}
\author{Zhipeng Lu}
\address{Shenzhen MSU--BIT University and Guangdong Laboratory of
Machine Perception and Intelligent Computing, Shenzhen 518172,
Guangdong, China}
\email{zhipeng.lu@hotmail.com}
\date{}
\begin{document}
\begin{abstract}
For every finite $P\subset\R^2$, we prove
$|\{p\cdot q:p,q\in P\}|\gg|P|^{3/4}$, improving the exponent
$199/295$. After a reduction to a sector of angle $\pi/6$, let
$N=|P|$, let $t$ be the number of dot products, and let $D$ be the
number of rays from the origin occupied by $P$. The
Szemer\'edi--Trotter theorem gives $t\gg\sqrt{ND}$, which is strong
when there are many directions. We prove an inequality in the opposite
direction, $N\ll t\sqrt D$: few dot products force many directions. It
rests on an arithmetic statement, which is our main result: $D\ge2$
distinct directions in an arc of width $\pi/6$ have pairwise cosines
of multiplicative rank $\gg\sqrt D$. To prove it we adapt to number
fields the mechanism of the recent machine-found proof of the
Erd\H{o}s--Tur\'an bound on prime factors of pairwise sums: the product
formula, a positive semidefinite correction at every place, and two
budgets paid for by the rank. The infinite places are new; there we
replace residue classes by the cells of a random dyadic grid in the
plane. When the directions of the points are those of integer vectors
with coordinates at most $X$ in absolute value, in particular for
points with such integer coordinates, the second budget can be replaced
by the heights of the directions, the rank then enters linearly, and
we obtain the nearly linear bound $\gg|P|/\log(2X)$. For $D$ equally
spaced directions we show, by a different argument, that the rank of
the cosines is $\gg D/\log^6(2D)$.
\end{abstract}
\maketitle

\section{Introduction}\label{sec:intro}

For a finite set $P\subset\R^2$, put
\[
 \DotSet(P)=\{p\cdot q:p,q\in P\},\qquad N=|P|,\qquad t=|\DotSet(P)|.
\]
How small can $t$ be? A geometric progression on a single ray has
$t=2N-1$, the grid $\{1,\ldots,m\}^2$ has $N=m^2$ and $t<2N$, and to
the best of our knowledge no set with $t=o(N)$ is known. In the other
direction, the Szemer\'edi--Trotter theorem \cite{ST} gives
$t\gg N^{2/3}$ (see \cite{HRS}), and this threshold stood until Hanson,
Roche-Newton, and Senger \cite{HRS} proved $t\gtrsim N^{2/3+1/3057}$
by sum--product methods. Kokkinos \cite{Kok} proves
$t\gtrsim N^{2/3+7/1425}$, and in \cite{Lu} we obtained
$t\gg N^{199/295}=N^{2/3+7/885}$. Gandhi \cite{Gandhi} described a
structural condition that every set with fewer than
$N^{(3/4)(1-\varepsilon)}$ dot products would have to satisfy. Here
$X\gtrsim Y$ allows a factor $(\log(2Y))^{-C}$, while $X\gg Y$ means
$X\ge cY$ with $c>0$ absolute, and $X\ll Y$ means $Y\gg X$.

In this paper we reach the exponent $3/4$.

\begin{theorem}\label{thm:main}
For every finite $P\subset\R^2$ with $|P|\ge2$,
\[
 |\DotSet(P)|\gg|P|^{3/4}.
\]
\end{theorem}

Self-pairs are included in $\DotSet(P)$. In particular, for every
$\varepsilon>0$ there is no set with fewer than
$N^{(3/4)(1-\varepsilon)}$ dot products once $N$ is large in terms of
$\varepsilon$.

Our proof uses no sum--product estimate. We first pass to a sector of
angle $\pi/6$ and let $D$ be the number of rays from the origin that
meet $P$. Applying the Szemer\'edi--Trotter theorem to the lines
$b\cdot x=\tau$, where $b$ is a fixed point of $P$ on each ray and
$\tau\in\DotSet(P)$, gives $t\gg\sqrt{ND}$
(Lemma~\ref{lem:incidence}). This is useful when there are many
directions. But a ray carrying $h$ points trivially produces $h$ dot
products, and for $D\approx N^{1/3}$ the two bounds together give only
$t\gg N^{2/3}$. What we need is a bound in the opposite direction,
saying that few dot products force \emph{many} directions:
\begin{equation}\label{eq:second}
 N\ll t\sqrt D .
\end{equation}
Together with $t\gg\sqrt{ND}$ it gives $N^3\ll t^4$, which is
Theorem~\ref{thm:main}. We prove \eqref{eq:second} by arithmetic: many
points on few rays force the angles between the rays to be
multiplicatively complicated. To make this precise, we define the
\emph{multiplicative rank} of a finite set of positive real numbers as
the rank of the subgroup of $\R_{>0}$ it generates, equivalently the
dimension over $\Q$ of the rational span of its logarithms.

\begin{theorem}[Angular rank theorem]\label{thm:angular}
Let $u_1,\ldots,u_D$ be distinct unit vectors in $\R^2$ whose angles
lie in an interval of width at most $\pi/6$, with $D\ge2$, and let
$\rho$ be the multiplicative rank of the cosines
$\{u_i\cdot u_j:i\ne j\}$. Then $D\ll\rho^2$.
\end{theorem}

The passage from Theorem~\ref{thm:angular} to \eqref{eq:second} is
short (Section~\ref{sec:reduction}). If each of $D$ rays carries $h$
points, we count dot products in multiplicative cosets and find that
the rank of the cosines is at most $2t/h-2$; hence $h\sqrt D\ll t$. A
prefix sum over the ray occupancies then gives \eqref{eq:second}
without a logarithmic loss.

The same computation shows that the exponent $3/4$ corresponds exactly
to the exponent $2$ in Theorem~\ref{thm:angular}: a bound
$D\ll_\beta\rho^\beta$ with $1<\beta\le2$ would give
$|\DotSet(P)|\gg_\beta N^{(2\beta-1)/(3\beta-2)}$. Thus $\beta=3/2$
would give $4/5$, and $\beta\to1$ would approach the exponent $1$,
which is best possible. We do not know whether any $\beta<2$ holds.
(The exponent $3/4$ itself can be exceeded slightly by a different
argument; see Remark~\ref{rem:beyond}.)
The value $\beta=1$ is impossible: the cyclotomic directions
$e^{2\pi\mathrm ik/M}$, $0\le k<M/12$, with $M$ odd, have $D\asymp M$,
and their cosines $\cos(2\pi k/M)$ are cyclotomic units up to the prime
$2$, of rank at most $\varphi(M)/2$, so $M$ with many small prime
factors makes $D/\rho$ unbounded. The grid $\{1,\ldots,m\}^2$, on the
other hand, gives only $D\asymp\rho\log\rho$.\footnote{Consider its
directions in the sector $0<y/x\le1/2$, of which there are
$\asymp m^2$, and write $c(v,w)$ for the cosine of the angle between
$v$ and $w$. The squared cosines are products and quotients of
positive integers at most $2m^2$, so $\rho\le\pi(2m^2)\ll m^2/\log m$. Conversely, let
$k=\lfloor m/4\rfloor$, $b=(k,1)$, and $e=(2,1)$. Every prime $p$ with
$k\lceil m/2\rceil<p\le km$ can be written as $p=ka+h$ with
$1\le h\le k$ and $m/2\le a<m$, and for $v=(a,h)$ we have
$c(b,v)^2/c(e,v)^2=5p^2/\bigl((k^2+1)(2a+h)^2\bigr)$. Since
$2a+h<3m$, the primes $p>3m$ in this range that do not divide
$5(k^2+1)$ give multiplicatively independent elements, and
$\rho\gg m^2/\log m$.} For rational directions,
Theorem~\ref{thm:angular} is an analogue over the Gaussian integers of
the Erd\H{o}s--Tur\'an problem on prime factors of pairwise sums,
discussed below, where no exponent below $2$ is known either.

When the directions are rational the method gives much more, and
neither the Szemer\'edi--Trotter theorem nor the infinite places are
needed.

\begin{theorem}[Rational directions]\label{thm:integer}
Let $P\subset\R^2$ be a finite set of $N\ge2$ points, each of which is
a nonnegative multiple of an integer vector whose coordinates are at
most $X$ in absolute value. Then
\[
 |\DotSet(P)|\gg\frac{N}{\log(2X)} .
\]
In particular, this holds for every $P\subset\Z^2$ whose points have
coordinates at most $X$ in absolute value.
\end{theorem}

The points on each ray are arbitrary; only the directions are
arithmetic. For the grid $\{1,\ldots,m\}^2$ the dot products are
positive integers at most $2m^2$, so Theorem~\ref{thm:integer} is sharp
up to the logarithm. It follows, by a weighted form of the reduction
of Section~\ref{sec:reduction}, from a version of
Theorem~\ref{thm:angular} for the directions of integer vectors, in
which the rank enters linearly and the price is the size of the
vectors.

\begin{theorem}[Rank and height]\label{thm:height}
Let $v_1,\ldots,v_n\in\Z^2$, $n\ge2$, be nonzero vectors whose
directions are distinct and lie in an arc of width at most $\pi/6$,
and let $\rho$ be the multiplicative rank of the cosines of the angles
between them. Then
\[
 \frac{\log3}2\,n(n-1)\le5\rho\sum_{i=1}^n\log|v_i|^2 .
\]
In particular, $n\le1+10\rho\log R$ if $|v_i|^2\le R$ for all $i$.
\end{theorem}

The directions of the grid, for which $D\asymp\rho\log\rho$, show that
Theorem~\ref{thm:height} is sharp up to the constant. In the proof of
Theorem~\ref{thm:angular} the rank is paid for twice
(Proposition~\ref{prop:abstract}). For integer vectors the second
payment is unnecessary: at a prime $p$ the negative part of the local
matrix is bounded by the $p$-adic valuations of the norms $|v_i|^2$, a
matching uses every vector once, and the sum over $p$ is the height.
For real directions we have no such bound: after the passage to
algebraic coordinates neither the heights nor the degree of the field
are under control, and the second budget is what replaces them. In
this sense the height is what separates the exponent $2$ of
Theorem~\ref{thm:angular} from the exponent $1$, and the exponent $3/4$
of Theorem~\ref{thm:main} from a nearly linear bound.

There is a second family of directions for which the rank is nearly
linear, and here no height is given in advance.

\begin{theorem}[Equally spaced directions]\label{thm:equal}
Let $D\ge2$ and $0<D\alpha\le\pi/6$, and let $\rho$ be the
multiplicative rank of the cosines $\cos(k\alpha)$, $1\le k<D$, of the
differences of the $D$ angles $0,\alpha,\ldots,(D-1)\alpha$. Then
\[
 \rho\gg\frac D{\log^6(2D)} .
\]
Consequently, if $P$ contains $h\ge1$ points other than the origin on
each of $D$ rays from the origin whose directions are equally spaced
with step $\alpha$, then $|\DotSet(P)|\ge h+c\,hD/\log^6(2D)$ with an
absolute constant $c>0$.
\end{theorem}

The cyclotomic directions considered above are equally spaced.
Applying Theorem~\ref{thm:equal} to all but the last of them, we see
that $D/\rho$, although unbounded, is at most a power of $\log D$ for
these directions. The proof is of a different nature from that of
Theorem~\ref{thm:angular}. With $z=e^{2\mathrm i\alpha}$ we have
$\cos^2(k\alpha)=(1+z^k)^2/(4z^k)$, so the cosines are governed by the
values at $z$ of the cyclotomic polynomials $\Phi_{2p}$ for odd primes
$p$. If $\cos\alpha$ is transcendental the cosines are multiplicatively
independent. Otherwise $z$ is an algebraic number, and there are two
cases. If the height of $z$ is large, the product formula forces, for
at least half of the primes $p$ between $D/2$ and $D$, a place at which
$\Phi_{2p}(z)$, suitably normalized, is much smaller than the numbers
$\Phi_{2q}(z)$ for the other primes $q$ in this interval. If the height
is small, the degree of $z$ is large, by Dobrowolski's theorem
\cite{Dob} or, if $z$ is a root of unity, because its order is at
least $6D$; many conjugates of $z$ are then close to the unit circle
and well separated, and a large sieve inequality shows that the numbers
$\log|1+z_\sigma^p|$, with $z_\sigma$ running over these conjugates,
form a matrix of large rank after a correction of rank at most two.
Both cases use that all the cosines are obtained from the single
number $z$, and we do not know how to combine them with the two
budgets for general directions.

The inequality $t\gg h\sqrt D$ for $h$ points on each of $D$ rays,
through which we prove \eqref{eq:second}, is itself an arithmetic
statement in disguise: applied to the sets $\{q^ku_i:0\le k<s\}$, it
implies that $D$ directions whose cosines lie in $B$ cosets of a cyclic
group $\langle q\rangle$ satisfy $D\ll B^2$, which is
Theorem~\ref{thm:angular} for cyclic groups. The general bounds for
unit equations are too weak for this purpose. Indeed, the Cayley
relation $x^2+y^2+z^2-2xyz=1$ satisfied by the three cosines of three
directions is a four-term unit equation in the group generated by the
cosines, and the bounds of \cite{ESS} for the number of its
nondegenerate solutions are exponential in the rank.

We prove Theorem~\ref{thm:angular} with a mechanism found by a
language model and made public in September 2026, in the form of a
Lean proof \cite{signedlaminar,AB}, for the problem of Erd\H{o}s and
Tur\'an
\cite{ErTu} on the number $p$ of primes dividing the pairwise sums of
an $n$-element set of positive integers. It gives $n\ll p^2$, where
for ninety years only $\log n\ll p$ was known. The two problems are
linked by the identity $2(u_i\cdot u_j)\zeta_i\zeta_j=z_i+z_j$ for
$\zeta_i=e^{\mathrm i\theta_i}$ and $z_i=\zeta_i^2$: up to normalizing
factors, the cosines are the pair sums of $D$ points of the unit
circle.

Here is the mechanism, for directions with coordinates in a number
field $L$. To every place $\ell$ of $L$ other than the given real
embedding we attach the matrix $W_\ell$ whose entries are the
valuations of the cosines at $\ell$. By the product formula these
matrices nearly cancel. At every place we construct a positive
semidefinite correction $Q_\ell$ with $W_\ell+\frac12Q_\ell\succeq0$ on
zero-sum vectors. The product formula, applied this time to the
cotangents, makes $\sum_\ell\mu_\ell Q_\ell$ a positive semidefinite
matrix with a negative gap in every off-diagonal entry. We then pay
for its trace with two budgets, each costing one factor of the rank
through a single maximal inequality (Lemma~\ref{lem:maximal}).

At the finite places the corrections come from the tree of residue
classes and the involution $[x:y]\mapsto[-y:x]$, as in the Lean proof
with the involution $x\mapsto-x$; this part is inherited. What is new
is the treatment of the infinite places, the independence of all
bounds from the degree of $L$, and the exact passage from real to
algebraic directions. At an infinite place we replace the residue
classes modulo $\fp^k$ by the cells of a random dyadic grid in the
plane, whose average represents the logarithm exactly. The corrections
are then expected sums of squares over cells, and we need no potential
theory. The arithmetic input is confined to the product formula and to
three congruence facts about a discrete valuation
(Lemma~\ref{lem:classes}).

Section~\ref{sec:reduction} reduces Theorem~\ref{thm:main} to
Theorem~\ref{thm:angular}. In Section~\ref{sec:budgets} we prove the
two-budget proposition and two lemmas on signed forests; that section
contains no number theory. In Section~\ref{sec:proof12} we prove
Theorem~\ref{thm:angular} from two local theorems, which we prove in
Sections~\ref{sec:finite} and \ref{sec:grid}.
Section~\ref{sec:main} completes the proof of Theorem~\ref{thm:main},
Section~\ref{sec:integer} contains the proofs of
Theorems~\ref{thm:integer} and \ref{thm:height}, and
Section~\ref{sec:equal} that of Theorem~\ref{thm:equal}.

Throughout, logarithms are natural. We write $\one$ for the all-ones
vector, $\one^\perp$ for the space of zero-sum vectors, and
$x_+=\max(x,0)$. For a real symmetric matrix $W$ with zero diagonal,
we put
\begin{gather*}
 \mm(W)=\max_{\mathcal A}\sum_{\{i,j\}\in\mathcal A}|W_{ij}|,
 \qquad
 \mm_-(W)=\max_{\mathcal A}\sum_{\{i,j\}\in\mathcal A}(-W_{ij})_+,\\
 Z(W)=\max\bigl\{-v^TWv:\one^Tv=0,\ |v_i|\le1\bigr\},
\end{gather*}
where $\mathcal A$ runs over the matchings of the index set. A
\emph{pseudometric} on $[n]=\{1,\ldots,n\}$ is a symmetric nonnegative
matrix with zero diagonal satisfying the triangle inequality.
Inequalities between matrices such as $K\ge(-W)_+$ are entrywise, and
$Q\succeq0$ denotes positive semidefiniteness. Sums $\sum_{i,j}$ run
over ordered pairs, including the diagonal. The rank of a finitely
generated abelian group means its torsion-free rank. Constants denoted
$C$ or $c$ are absolute and may change from line to line.

\section{Reduction to the angular rank theorem}\label{sec:reduction}

Let $P\subset\R^2$ be finite with $N=|P|\ge2$. Removing the origin
changes $N$ and $|\DotSet(P)|$ by at most one, and one of twelve
half-open sectors of angle $\pi/6$ with apex at the origin contains at
least $(N-1)/12$ points of $P\setminus\{0\}$; the dot products of a
subset of $P$ form a subset of $\DotSet(P)$. In this section and in
Section~\ref{sec:main} we therefore assume that $P$ is nonempty, that
$0\notin P$, and that $P$ lies in a sector of angle $\pi/6$; we no
longer require $N\ge2$. Then all dot products are positive. Let $u_1,\ldots,u_D$ be the unit vectors of the rays from
the origin that meet $P$. We choose a point $b_i\in P$ on the $i$th ray
and write $P\cap\R_{>0}u_i=A_ib_i$ with $A_i\subset\R_{>0}$, $1\in A_i$,
and $|A_i|=h_i$, so that $N=\sum_ih_i$. Put $g_{ij}=b_i\cdot b_j>0$;
then $u_i\cdot u_j=g_{ij}/\sqrt{g_{ii}g_{jj}}$, and
\begin{equation}\label{eq:products}
 \DotSet(P)=\bigcup_{i,j}g_{ij}A_iA_j .
\end{equation}

\begin{lemma}[Directional incidence bound]\label{lem:incidence}
$t\gg\sqrt{ND}$.
\end{lemma}
\begin{proof}
The lines $b_i\cdot x=\tau$, with $1\le i\le D$ and
$\tau\in\DotSet(P)$, are $L\le Dt$ distinct lines, since different $i$
give different directions. Every point of $P$ lies on exactly one of
them for each $i$, so they have $ND$ incidences with $P$.
Szemer\'edi--Trotter \cite{ST} gives
\[
 ND\le C\bigl(N^{2/3}L^{2/3}+N+L\bigr),
\]
so at least one term on the right is at least $ND/(3C)$.
If $ND\le3CN$, then $D\le3C$, and the heaviest ray carries at least
$N/(3C)$ points, which its own pin $b_i$ maps injectively into
$\DotSet(P)$; hence $t\ge N/(3C)$.
If $ND\le3CL\le3CDt$, then again $t\ge N/(3C)$.
If $ND\le3CN^{2/3}(Dt)^{2/3}$, cubing gives $ND\le27C^3t^2$.
Since $D\le N$, each case yields $t\gg\sqrt{ND}$.
This is the standard pinned directional estimate, also recorded in
\cite[Lemma 4.2]{Kok}.
\end{proof}

Dot products pay for rank: if many products $g_{ij}A_iA_j$ fit into a
palette of $t$ values, the $g_{ij}$ must satisfy many multiplicative
relations. The only sumset estimate we need is a weak form of Freiman's
lemma.

\begin{lemma}\label{lem:freiman}
Let $H\subset\R_{>0}$ be finite with $1\in H$, $|H|=h$, and
multiplicative rank $r$. Then $|HH|\ge(1+r/2)h$.
\end{lemma}
\begin{proof}
If $r=0$, then $H=\{1\}$. Otherwise let $\varphi$ be a coordinate map
of the $r$-dimensional rational vector space spanned by $\log H$ onto
$\Q^r$, and put $A=\varphi(\log H)\subset\Q^r\subset\R^r$. Then
$|A|=h$ and $|A+A|=|HH|$, because $\varphi(\log x)+\varphi(\log y)$
determines $xy$. Since $0\in A$ and $A$ spans $\Q^r$ over $\Q$, the set
$A$ is not contained in an affine hyperplane of $\R^r$; in particular
$h\ge r+1$. Freiman's lemma \cite[Lemma 5.13]{TV} gives
$|A+A|\ge(r+1)h-r(r+1)/2$, and
\[
 (r+1)h-\frac{r(r+1)}2-\Bigl(1+\frac r2\Bigr)h=\frac r2(h-r-1)\ge0.
 \qedhere
\]
\end{proof}

\begin{lemma}[Dot products pay for rank]\label{lem:rank-cost}
Let $d,h\ge1$, let $g_{ij}>0$, $1\le i,j\le d$, be real numbers, and
let $A_1,\ldots,A_d\subset\R_{>0}$ be sets of $h$ elements each. If a
finite set $T$ contains $g_{ij}A_iA_j$ for all $i,j$, then the
multiplicative rank $\rho$ of the numbers $g_{ij}/\sqrt{g_{ii}g_{jj}}$
satisfies
\[
 \rho\le\frac{2|T|}h-2.
\]
\end{lemma}
\begin{proof}
Replacing $A_i$ by $A_i/a_i$ for some $a_i\in A_i$ and $g_{ij}$ by
$a_ia_jg_{ij}$ changes neither the sets $g_{ij}A_iA_j$ nor the numbers
$g_{ij}/\sqrt{g_{ii}g_{jj}}$, so we may assume $1\in A_i$ for all $i$.
Dividing all $g_{ij}$ and $T$ by $g_{11}$, we may assume $g_{11}=1$.

Let $H=A_1$, $\Gamma=\langle H\rangle$, $r=\rank\Gamma$, and
$V=\bigcup_ig_{1i}A_i$. Then $H=g_{11}A_1\subset V$ and $HV\subset T$,
because $a_1g_{1i}a\in g_{1i}A_1A_i$. Suppose $V$ meets $m_1$ cosets of
$\Gamma$ in $\R_{>0}$. The identity coset contains $HH$, which has at
least $(1+r/2)h$ elements by Lemma~\ref{lem:freiman}, and each of the
other $m_1-1$ cosets $v\Gamma$, $v\in V$, contains $Hv$, which has $h$
elements. These sets are disjoint, so
\[
 |HV|\ge\Bigl(1+\frac r2\Bigr)h+(m_1-1)h.
\]
Let $\Gamma_1$ be the group generated by $\Gamma$ and one element of
$V$ from each of the other $m_1-1$ cosets. Then $V\subset\Gamma_1$ and
$\rank\Gamma_1\le r+m_1-1$. Moreover $A_i\subset\Gamma_1$ for every
$i$, because $g_{1i}a\in V$ for $a\in A_i$ and $g_{1i}=g_{1i}\cdot1\in V$.

Suppose the numbers $g_{ij}$ meet $m_2$ cosets of $\Gamma_1$; the
identity coset occurs since $g_{11}=1$. For each of the other $m_2-1$
cosets choose a pair $(i,j)$ with $g_{ij}$ in it. The set
$g_{ij}A_i=g_{ij}A_i\cdot1\subset g_{ij}A_iA_j\subset T$ has $h$
elements and lies in that coset, because $A_i\subset\Gamma_1$. These
$m_2-1$ sets are disjoint from each other and from $HV\subset\Gamma_1$.
Hence
\[
 |T|\ge|HV|+(m_2-1)h\ge h\Bigl(1+\frac r2+(m_1-1)+(m_2-1)\Bigr).
\]
Let $\Gamma_2$ be the group generated by $\Gamma_1$ and the $m_2-1$
chosen $g_{ij}$. Every $g_{ij}$ lies in $\Gamma_2$, and
\[
 \rank\Gamma_2\le r+m_1+m_2-2
 \le2\Bigl(\frac r2+(m_1-1)+(m_2-1)\Bigr)
 \le2\Bigl(\frac{|T|}h-1\Bigr).
\]
Finally
$\log\bigl(g_{ij}/\sqrt{g_{ii}g_{jj}}\bigr)
=\log g_{ij}-\frac12\log g_{ii}-\frac12\log g_{jj}$ lies in the
rational span of $\log\Gamma_2$, whose dimension is $\rank\Gamma_2$.
So $\rho\le\rank\Gamma_2\le2|T|/h-2$.
\end{proof}

By \eqref{eq:products}, if each of the $D$ rays carries exactly $h$
points, the multiplicative rank of the cosines $u_i\cdot u_j$ is at
most $2t/h-2$.

\begin{lemma}[Prefix sum]\label{lem:prefix}
Assume Theorem~\ref{thm:angular}. Then $N\ll t\sqrt D$.
\end{lemma}
\begin{proof}
We order the occupancies as $h_1\ge h_2\ge\cdots\ge h_D$. For $j\ge2$ we keep
exactly $h_j$ points on each of the first $j$ rays. The resulting set
has $j$ rays with $h_j$ points each, lies in the same sector, and its
dot products belong to $\DotSet(P)$. Lemma~\ref{lem:rank-cost} and
Theorem~\ref{thm:angular} give $j\ll(2t/h_j)^2$, that is,
$h_j\ll tj^{-1/2}$. For $j=1$, the pin $b_1$ maps its own ray
injectively into $\DotSet(P)$, so $h_1\le t$. Summing,
\[
 N=\sum_{j=1}^Dh_j\ll t\sum_{j=1}^Dj^{-1/2}\ll t\sqrt D. \qedhere
\]
\end{proof}

The ordering of the occupancies replaces a dyadic decomposition of the
rays, which would cost a factor $\log D$. If Theorem~\ref{thm:angular}
is replaced by a bound $D\ll_\beta\rho^\beta$ with $1<\beta\le2$, the
same proof gives $N\ll_\beta tD^{1-1/\beta}$, and with
Lemma~\ref{lem:incidence} this is
$|\DotSet(P)|\gg_\beta N^{(2\beta-1)/(3\beta-2)}$, as stated in the
introduction.

\section{Two budgets, and signed forests}\label{sec:budgets}

This section contains no number theory. Throughout, $n\ge2$.

\subsection{A maximal inequality}
The following inequality controls a choice that may depend on the
place. We shall apply it twice, to quadratic forms and to signed
matchings.

\begin{lemma}[Maximal inequality]\label{lem:maximal}
Let $\cL$ be a finite set with weights $\mu_\ell>0$, let
$V\subset\R^{\cL}$ be a linear subspace of dimension $r$, and put
$\|h\|=\sum_\ell\mu_\ell|h(\ell)|$. For every nonempty family
$\mathcal H\subset V$ with $\sup_{h\in\mathcal H}\|h\|<\infty$,
\[
 \sum_\ell\mu_\ell\sup_{h\in\mathcal H}|h(\ell)|
 \le r\sup_{h\in\mathcal H}\|h\|.
\]
\end{lemma}
\begin{proof}
If $r=0$ there is nothing to prove. Otherwise we fix a basis of $V$ and
choose $e_1,\ldots,e_r$ in the unit ball of $V$ maximizing the absolute
value of the determinant of their coordinate matrix. The maximum exists
by compactness and is positive, and $\|e_k\|=1$ for all $k$. If
$h=\sum_ka_ke_k$ has $\|h\|\le1$, replacing $e_k$ by $h$ multiplies the
determinant by $a_k$, so $|a_k|\le1$ and
$|h(\ell)|\le\sum_k|e_k(\ell)|=:\lambda(\ell)$. By homogeneity
$|h(\ell)|\le\lambda(\ell)\|h\|$ for all $h\in V$, and
$\sum_\ell\mu_\ell\lambda(\ell)=\sum_k\|e_k\|=r$. Take the supremum
over $h\in\mathcal H$ and sum over $\ell$. This is the argument of
Auerbach's lemma \cite[Proposition 1.c.3]{LT}.
\end{proof}

\subsection{Local certificates and the two budgets}

\begin{definition}\label{def:certificate}
Let $W$ be a real symmetric $n\times n$ matrix with zero diagonal, and
let $0\le\theta<1$ and $C_1,C_2\ge1$. A \emph{certificate} for $W$ with
constants $(\theta,C_1,C_2)$ consists of a positive semidefinite matrix
$Q$ and a number $\delta\ge0$ such that, with $E=\one^TQ\one$,
\begin{gather}
 W+\tfrac12Q\succeq0\quad\text{on }\one^\perp,
 \label{eq:cert-pos}\\
 \tr Q\le\theta E+C_1\,\mm(W)+C_1n\delta,
 \label{eq:cert-trace}\\
 n\,\mm_-(W)+n^2\delta+3\sum_{i,j}W_{ij}\le C_2\bigl(E+Z(W)\bigr).
 \label{eq:cert-joint}
\end{gather}
\end{definition}

The number $\delta$ records a linear defect in the trace estimate; it
will be $0$ at finite places and $1$ at infinite places. The left side
of \eqref{eq:cert-joint} is signed: a certificate does not bound
$n\,\mm_-(W)$ and $\sum W_{ij}$ separately, only the displayed
combination, and this is what allows the trace defects to be paid for
after all places have been summed. In both local constructions the
negative part of $W$ is dominated by a pseudometric, and
\eqref{eq:cert-joint} is verified through the following lemma.

\begin{lemma}[Spreading]\label{lem:spread}
Let $K$ be a pseudometric on $[n]$ with $K\ge(-W)_+$. Then
$n\,\mm_-(W)\le\sum_{i,j}K_{ij}$. Consequently
\eqref{eq:cert-joint} follows from
\[
 \sum_{i,j}K_{ij}+n^2\delta+3\sum_{i,j}W_{ij}\le C_2\bigl(E+Z(W)\bigr).
\]
\end{lemma}
\begin{proof}
For a matching $\mathcal A$ the triangle inequality
$K_{ij}\le K_{ki}+K_{kj}$, summed over $k$, gives
\[
 n\sum_{\{i,j\}\in\mathcal A}K_{ij}
 \le\sum_k\sum_{\{i,j\}\in\mathcal A}\bigl(K_{ki}+K_{kj}\bigr)
 \le\sum_{k,i}K_{ki},
\]
because each index is matched at most once.
\end{proof}

\begin{proposition}[Two budgets]\label{prop:abstract}
Let $(W_\ell)_{\ell\in\cL}$ be a finite family of real symmetric
$n\times n$ matrices with zero diagonal and weights $\mu_\ell>0$, each
with a certificate $(Q_\ell,\delta_\ell)$ with the same constants
$(\theta,C_1,C_2)$. Put $Q=\sum_\ell\mu_\ell Q_\ell$ and
$F=-\sum_\ell\mu_\ell W_\ell$, and suppose that for some $g>0$ and
$0\le b\le1$
\[
 Q_{ij}\le-g,\qquad0\le F_{ij}\le bg\qquad(i\ne j),
\]
and that $\dim_\R\operatorname{span}\{W_\ell:\ell\in\cL\}\le\rho$ with
$\rho\ge1$. Then
\[
 (1-\theta)\,n\le14\,C_1C_2\,\rho^2 .
\]
\end{proposition}
\begin{proof}
Put $T=\tr Q$ and $G=-\sum_{i\ne j}Q_{ij}\ge gn(n-1)>0$. Since
$Q\succeq0$ we have $0\le\one^TQ\one=T-G$, hence
\begin{equation}\label{eq:TG}
 0<G\le T,\qquad\one^TQ\one\le T,\qquad\sum_{i,j}|Q_{ij}|=T+G\le2T,\qquad
 F_{\rm tot}:=\sum_{i,j}F_{ij}\le bgn(n-1)\le T .
\end{equation}
Let $V\subset\R^{\cL}$ be the linear span of the functions
$\ell\mapsto W_\ell(i,j)$, $1\le i,j\le n$, with the norm
$\|h\|=\sum_\ell\mu_\ell|h(\ell)|$. These functions are the rows of the
matrix whose columns are the vectorized $W_\ell$, so $\dim V$ equals
the dimension of the span of the $W_\ell$, which is at most $\rho$.

\emph{The quadratic budget.} Let $v\in\R^n$ with $\one^Tv=0$ and
$|v_i|\le1$, and put
$h_v(\ell)=v^TW_\ell v=\sum_{i,j}v_iv_jW_\ell(i,j)$, so that $h_v\in V$.
By \eqref{eq:cert-pos}, $(-h_v(\ell))_+\le\frac12v^TQ_\ell v$, and
$\sum_\ell\mu_\ell h_v(\ell)=-v^TFv$. Hence, by \eqref{eq:TG},
\[
 \|h_v\|=\sum_\ell\mu_\ell h_v(\ell)+2\sum_\ell\mu_\ell(-h_v(\ell))_+
 \le|v^TFv|+v^TQv\le F_{\rm tot}+\sum_{i,j}|Q_{ij}|\le3T .
\]
Since $Z(W_\ell)=\max_v(-h_v(\ell))\le\sup_v|h_v(\ell)|$,
Lemma~\ref{lem:maximal}, applied to the family of all $h_v$, gives
\begin{equation}\label{eq:B2}
 \sum_\ell\mu_\ell Z(W_\ell)\le3\rho T .
\end{equation}
The maximizing vector may depend on $\ell$; the lemma pays for this
choice with one factor $\rho$, the point being that
$v\mapsto v^TW_\ell v$ is linear in $W_\ell$.

\emph{The joint budget.} Put
\[
 \cJ=n\sum_\ell\mu_\ell\,\mm_-(W_\ell),\qquad
 \delta_*=\sum_\ell\mu_\ell\delta_\ell .
\]
Summing \eqref{eq:cert-joint} with weights and using
$\sum_\ell\mu_\ell\sum_{i,j}W_\ell(i,j)=-F_{\rm tot}$, \eqref{eq:TG},
and \eqref{eq:B2},
\begin{equation}\label{eq:K}
 \cJ+n^2\delta_*
 \le C_2\Bigl(\one^TQ\one+\sum_\ell\mu_\ell Z(W_\ell)\Bigr)+3F_{\rm tot}
 \le C_2(1+3\rho)T+3T\le7C_2\,\rho T .
\end{equation}

\emph{The matching budget.} Fix $i\ne j$. Since
$\sum_\ell\mu_\ell W_\ell(i,j)=-F_{ij}\le0$,
\begin{equation}\label{eq:pair}
 \sum_\ell\mu_\ell|W_\ell(i,j)|
 =2\sum_\ell\mu_\ell(-W_\ell(i,j))_+-F_{ij}
 \le2\sum_\ell\mu_\ell(-W_\ell(i,j))_+ .
\end{equation}
For a matching $\mathcal A$ and signs $\varepsilon_{ij}\in\{\pm1\}$,
the function
$h(\ell)=\sum_{\{i,j\}\in\mathcal A}\varepsilon_{ij}W_\ell(i,j)$ lies
in $V$, and by \eqref{eq:pair}
\[
 \|h\|\le\sum_{\{i,j\}\in\mathcal A}\sum_\ell\mu_\ell|W_\ell(i,j)|
 \le2\sum_\ell\mu_\ell\sum_{\{i,j\}\in\mathcal A}(-W_\ell(i,j))_+
 \le\frac2n\,\cJ ,
\]
since the inner sum is at most $\mm_-(W_\ell)$. The supremum of
$|h(\ell)|$ over all signed matchings is $\mm(W_\ell)$. A second
application of Lemma~\ref{lem:maximal} gives
\begin{equation}\label{eq:match}
 \sum_\ell\mu_\ell\,\mm(W_\ell)\le\frac{2\rho}n\,\cJ .
\end{equation}

\emph{The trace.} We sum \eqref{eq:cert-trace} with weights $\mu_\ell$,
use $\one^TQ\one\le T$, multiply by $n$, and insert \eqref{eq:match}
and \eqref{eq:K}:
\begin{align*}
 (1-\theta)\,nT
 &\le C_1n\sum_\ell\mu_\ell\,\mm(W_\ell)+C_1n^2\delta_*
 \le2C_1\rho\,\cJ+C_1n^2\delta_*\\
 &\le2C_1\rho\,(\cJ+n^2\delta_*)\le14\,C_1C_2\,\rho^2T .
\end{align*}
Dividing by $T>0$ proves the proposition.
\end{proof}

Both factors $\rho$ come from Lemma~\ref{lem:maximal}: in the
quadratic budget it pays for choosing the best test vector separately
at each place, and in the matching budget for choosing the best
matching separately at each place. The factor $n$ in front of
$\mm_-(W)$ in \eqref{eq:cert-joint} is supplied in the local
constructions by the triangle inequality, through
Lemma~\ref{lem:spread}. The two budgets enter only after summation
over $\ell$.

\subsection{Signed forests}
A \emph{signed forest} on a finite set $X$ consists of a sign function
$\epsilon\colon X\to\{\pm1\}$ and a finite family $\mathcal F$ of
subsets of $X$, the \emph{nodes}, with weights $w_U>0$, such that any
two nodes are disjoint or nested. Maximal nodes are \emph{roots}. For a
node $U$ let $a_U,b_U$ be the numbers of positive and negative elements
of $U$, $k_U=a_U+b_U=|U|$, and $d_U=a_U-b_U$. Define $X\times X$
matrices
\[
 M=\sum_{U\in\mathcal F}w_U\one_U\one_U^T,\qquad
 Q=\sum_{U\in\mathcal F}w_U(\epsilon\one_U)(\epsilon\one_U)^T
 =\diag(\epsilon)\,M\,\diag(\epsilon),
\]
and let $C$ be the \emph{opposite-sign part} of $M$: $C_{xy}=M_{xy}$
if $\epsilon_x\ne\epsilon_y$, and $C_{xy}=0$ otherwise. Clearly
$M,Q\succeq0$, and $C\ge0$ has zero diagonal. Cells or classes that
give the same subset of $X$ at several levels are merged into one node
by adding their weights.

\begin{lemma}[Signed forests]\label{lem:forest}
With this notation:
\begin{enumerate}
\item[(i)] $\tr Q=\sum_Uw_Uk_U$, \ $\one^TQ\one=\sum_Uw_Ud_U^2$, \
 $\sum_{x,y}C_{xy}=2\sum_Uw_Ua_Ub_U$.
\item[(ii)] There is a matching $\mathcal A$ of $X$ into pairs of
 opposite sign, each pair lying in a common node, such that every node
 $U$ contains exactly $\min(a_U,b_U)$ pairs of $\mathcal A$, and
 \[
  \sum_{\{x,y\}\in\mathcal A}C_{xy}=\sum_Uw_U\min(a_U,b_U)=:J .
 \]
\item[(iii)] $\displaystyle\sum_{U:\,k_U\ge2}w_Uk_U
 \le\frac12\sum_{U:\,k_U\ge2}w_Ud_U^2+\frac52\,J$.
\item[(iv)] Let $v_x=\epsilon_x$ if $x$ is matched by $\mathcal A$ and
 $v_x=0$ otherwise. Then $\sum_{x\in R}v_x=0$ for every root $R$,
 hence $\one^Tv=0$; $|v_x|\le1$; and
 \[
  -v^TCv\ge\frac12\sum_{x,y}C_{xy}-\frac14\,\one^TQ\one .
 \]
\end{enumerate}
\end{lemma}
\begin{proof}
(i) $Q_{xx}=\sum_{U\ni x}w_U$, so $\tr Q=\sum_Uw_U|U|$;
$\one^TQ\one=\sum_Uw_U(\sum_{x\in U}\epsilon_x)^2$; and
$\sum_{x,y}C_{xy}=\sum_Uw_U\,\#\{(x,y)\in U^2:\epsilon_x\ne\epsilon_y\}$.

(ii) We process the nodes from the bottom up, each node after all nodes
properly contained in it; distinct nodes that are not nested are
disjoint, so their order is immaterial. At the node $U$ we match as many
currently unmatched positive elements of $U$ with currently unmatched
negative elements of $U$ as possible. Every pair created inside $U$ or
inside a descendant of $U$ lies in $U$, and every pair created later,
at a strict ancestor, has at most one end in $U$: its two ends were
unmatched after $U$ was processed, and at that moment one of the two
colors of $U$ was exhausted. Hence, when $U$ is processed, all elements
of the minority color of $U$ become matched inside $U$, and the number
of pairs inside $U$ is exactly $\min(a_U,b_U)$ forever after. Finally
\[
 \sum_{\{x,y\}\in\mathcal A}C_{xy}
 =\sum_{\{x,y\}\in\mathcal A}\ \sum_{U\ni x,y}w_U
 =\sum_Uw_U\,\#\{\text{pairs inside }U\}=J .
\]

(iii) For integers $a,b\ge0$ with $k=a+b\ge2$,
\begin{equation}\label{eq:node}
 k\le\frac12(a-b)^2+\frac52\min(a,b).
\end{equation}
Indeed, if $\min(a,b)=0$ then $k=|a-b|\ge2$ and $k\le k^2/2$. Otherwise
put $m=\min(a,b)\ge1$ and $x=|a-b|$; then \eqref{eq:node} reads
$x-x^2/2\le m/2$, and $x-x^2/2\le1/2\le m/2$ for all real $x$.
Multiply \eqref{eq:node} by $w_U$ and sum over the nodes with
$k_U\ge2$; the last term is at most $\frac52J$ because $J$ sums over
all nodes.

(iv) Matched pairs have opposite signs and both ends in a common node,
hence in a common root; so $v$ sums to zero on every root and
$\one^Tv=0$. In the node $U$, the minority color is entirely matched
inside $U$ by (ii), and ancestors can only add matched elements, so the
numbers $p_U,q_U$ of matched positive and negative elements of $U$
satisfy $p_U,q_U\ge\min(a_U,b_U)$. Since $v_xv_y=-1$ for matched $x,y$
of opposite sign,
\[
 -v^TCv=\sum_Uw_U\sum_{\substack{x,y\in U\\\epsilon_x\ne\epsilon_y}}(-v_xv_y)
 =\sum_Uw_U\cdot2p_Uq_U\ge2\sum_Uw_U\min(a_U,b_U)^2 .
\]
For reals $a,b\ge0$ one has $2\min(a,b)^2\ge ab-\frac14(a-b)^2$; with
$a\le b$ this is $(3a-b)^2\ge0$. Hence
\[
 -v^TCv\ge\sum_Uw_U\Bigl(a_Ub_U-\frac14d_U^2\Bigr)
 =\frac12\sum_{x,y}C_{xy}-\frac14\,\one^TQ\one
\]
by (i).
\end{proof}

The forests we meet live on a set $X$ of \emph{labels} that maps to
the index set $[n]$: at a finite place $X=[n]$, and at an infinite
place $X$ consists of two signed copies of each index. The following
lemma transports the two outputs of Lemma~\ref{lem:forest}, the trace
inequality (iii) and the balanced witness (iv), to a matrix on $[n]$.

\begin{lemma}[Projection to the indices]\label{lem:projection}
Let $m\ge1$ be an integer, let $\pi\colon X\to[n]$ have fibers of size
at most $m$, and let $W$ be a real symmetric $n\times n$ matrix with
zero diagonal. Assume that
\[
 W_{\pi(x)\pi(y)}\ge C_{xy}\qquad\text{whenever }x,y\text{ lie in a
 common root and }\epsilon_x\ne\epsilon_y,
\]
and put $H=\sum(W_{\pi(x)\pi(y)})_+$, the sum over the ordered pairs
$x,y$ in a common root with $\epsilon_x=\epsilon_y$. Then
\begin{align}
 \sum_{U:\,k_U\ge2}w_Uk_U
 &\le\frac12\sum_{U:\,k_U\ge2}w_Ud_U^2+\frac52(2m-1)\,\mm(W),
 \label{eq:proj-trace}\\
 \sum_{x,y}C_{xy}&\le2m^2Z(W)+\frac12\,\one^TQ\one+2H .
 \label{eq:proj-mass}
\end{align}
\end{lemma}
\begin{proof}
Let $\mathcal A$ be the matching of Lemma~\ref{lem:forest}(ii). A pair
$\{x,y\}\in\mathcal A$ lies in a common node, so $C_{xy}>0$ and
$W_{\pi(x)\pi(y)}\ge C_{xy}>0=W_{\pi(x)\pi(x)}$; hence
$\pi(x)\ne\pi(y)$. We give the pairs of $\mathcal A$ independent
priorities, uniform on $[0,1]$, and keep a pair $\{x,y\}$ if its
priority is strictly smaller than that of every other pair of
$\mathcal A$ having an end in the fiber of $\pi(x)$ or in the fiber of
$\pi(y)$. These two fibers contain at most $2m-2$ labels other than $x$
and $y$, and every label lies in at most one pair, so $\{x,y\}$ has at
most $2m-2$ competitors; as ties have probability zero, it is kept
with probability at least $1/(2m-1)$. Two kept pairs have no common
projected index, since otherwise each would have a strictly smaller
priority than the other; so the kept pairs project to a matching of
$[n]$, whose edge
$\pi(x)\pi(y)$ carries the weight $C_{xy}\le|W_{\pi(x)\pi(y)}|$. Their
total weight is therefore at most $\mm(W)$ for every outcome, and
taking expectations gives $J\le(2m-1)\,\mm(W)$. With
Lemma~\ref{lem:forest}(iii) this is \eqref{eq:proj-trace}.

For \eqref{eq:proj-mass} let $v$ be the vector of
Lemma~\ref{lem:forest}(iv), choose independent uniform signs
$\eta_R\in\{\pm1\}$, one for each root, and put
\[
 \tilde v_i=\frac1m\sum_{x:\,\pi(x)=i}\eta_{R(x)}v_x\qquad(1\le i\le n),
\]
where $R(x)$ is the root of $x$ and the sum runs over the labels lying
in some root. For every choice of the signs, $|\tilde v_i|\le1$ and
$\sum_i\tilde v_i=\frac1m\sum_R\eta_R\sum_{x\in R}v_x=0$, so
$-\tilde v^TW\tilde v\le Z(W)$. Expanding, and using
$\EE[\eta_R\eta_{R'}]=\one_{R=R'}$,
\[
 m^2\,\EE\bigl[-\tilde v^TW\tilde v\bigr]
 =\sum_{x,y\text{ in a common root}}(-v_xv_y)\,W_{\pi(x)\pi(y)} .
\]
For $\epsilon_x\ne\epsilon_y$ one has $-v_xv_y\in\{0,1\}$ and
$W_{\pi(x)\pi(y)}\ge C_{xy}$, so these terms sum to at least
$\sum_{x,y}(-v_xv_y)C_{xy}=-v^TCv$; recall that $C_{xy}=0$ unless $x$
and $y$ have opposite signs and lie in a common node. For
$\epsilon_x=\epsilon_y$ one has $-v_xv_y\in\{-1,0\}$, so these terms
sum to at least $-H$. Hence
\[
 m^2Z(W)\ge-v^TCv-H\ge\frac12\sum_{x,y}C_{xy}-\frac14\,\one^TQ\one-H
\]
by Lemma~\ref{lem:forest}(iv).
\end{proof}

\section{Proof of Theorem~\ref{thm:angular}}\label{sec:proof12}

Let $u_1,\ldots,u_n$, $n\ge2$, be distinct unit vectors whose angles
$\theta_1,\ldots,\theta_n$ lie in an interval of width at most $\pi/6$.
Write
\[
 c_{ij}=u_i\cdot u_j,\qquad\Delta_{ij}=\det(u_i,u_j),\qquad
 F_{ij}=-\log c_{ij}\quad(i\ne j),\qquad F_{ii}=0 .
\]
For $i\ne j$ we have $c_{ij}=\cos(\theta_i-\theta_j)$ and
$0<|\theta_i-\theta_j|\le\pi/6$, so
\[
 \sqrt3/2\le c_{ij}<1\qquad(i\ne j).
\]
We call this condition the \emph{band}. The proof uses the hypothesis
on the angles only through it: from here on, the $u_i$ may be any unit
vectors in the band. Since they are unit vectors,
$c_{ij}^2+\Delta_{ij}^2=1$. Hence $0<|\Delta_{ij}|\le\frac12$ for
$i\ne j$, and
\[
 0\le F_{ij}\le f:=\log(2/\sqrt3),\qquad
 \log\frac{c_{ij}}{|\Delta_{ij}|}\ge g:=\tfrac12\log3\qquad(i\ne j).
\]
Put $b=f/g<\frac13$.

\subsection{Algebraic coordinates}
We first assume that all coordinates $u_{i,1},u_{i,2}$ are algebraic, and
let $L\subset\R$ be the number field they generate, with its given real
embedding $\sigma_0$. The places of $L$ other than $\sigma_0$ are
\begin{itemize}
\item the finite primes $\fp$, with weight $\mu_{\fp}=\log N\fp$ and
 local matrix $W_{\fp}(i,j)=\ord_{\fp}(c_{ij})$ for $i\ne j$;
\item the embeddings $\sigma\colon L\hookrightarrow\C$ with
 $\sigma\ne\sigma_0$, each with weight $\mu_\sigma=1$ (a complex place
 contributes its two conjugate embeddings separately), and local matrix
 $W_\sigma(i,j)=-\log|\sigma(c_{ij})|$ for $i\ne j$.
\end{itemize}
All local matrices have zero diagonal. The product formula
\cite[Theorem 7.15]{Milne} reads, for $\alpha\in L^\times$,
\begin{equation}\label{eq:product}
 \sum_{\fp}\log N\fp\,\ord_{\fp}(\alpha)
 =\sum_{\sigma\colon L\hookrightarrow\C}\log|\sigma(\alpha)| ,
\end{equation}
the right-hand sum including $\sigma_0$; it is the logarithm of the
identity $N\bigl((\alpha)\bigr)=|N_{L/\Q}(\alpha)|$. Applied to
$\alpha=c_{ij}$ it gives
\begin{equation}\label{eq:productW}
 \sum_\ell\mu_\ell W_\ell=-F .
\end{equation}

At an embedding $\sigma\ne\sigma_0$ put $x_i=\sigma(u_{i,1})$,
$y_i=\sigma(u_{i,2})$, $\zeta_i=x_i+\mathrm iy_i$, and
$z_i=\zeta_i^2$, where $\mathrm i$ is the imaginary unit of $\C$. From
$x_i^2+y_i^2=1$ we get $\zeta_i(x_i-\mathrm iy_i)=1$, so
$\zeta_i\ne0$ and $1/\zeta_i=x_i-\mathrm iy_i$. A direct expansion
gives $\zeta_i/\zeta_j=\sigma(c_{ij})-\mathrm i\sigma(\Delta_{ij})$ and
$\zeta_j/\zeta_i=\sigma(c_{ij})+\mathrm i\sigma(\Delta_{ij})$, hence,
with $i\ne j$ in the last identity,
\begin{equation}\label{eq:conj-param}
 \sigma(c_{ij})=\frac{z_i+z_j}{2\zeta_i\zeta_j},\qquad
 \sigma(\Delta_{ij})=\mathrm i\,\frac{z_i-z_j}{2\zeta_i\zeta_j},\qquad
 \Bigl|\frac{\sigma(c_{ij})}{\sigma(\Delta_{ij})}\Bigr|
 =\frac{|z_i+z_j|}{|z_i-z_j|}.
\end{equation}
Since $c_{ij},\Delta_{ij}\ne0$ for $i\ne j$ and $z_i\ne0$, the $2n$
numbers $\pm z_i$ are distinct, and
\[
 W_\sigma(i,j)=\log\frac{2\sqrt{|z_iz_j|}}{|z_i+z_j|}\qquad(i\ne j),
\]
because $|\zeta_i\zeta_j|=\sqrt{|z_iz_j|}$.

\subsection{The two local theorems}
The following theorems provide the certificates of
Definition~\ref{def:certificate}. The first is proved in
Section~\ref{sec:finite}, the second in Section~\ref{sec:grid}.

\begin{theorem}[Finite places]\label{thm:finite}
Let $\fp$ be a finite prime of $L$ and $W=W_{\fp}$. Then $(-W)_+$ is a
pseudometric, and there is a matrix $Q\succeq0$ with
\[
 Q_{ij}\le\ord_{\fp}(\Delta_{ij})-\ord_{\fp}(c_{ij})\qquad(i\ne j)
\]
such that $(Q,0)$ is a certificate for $W$ with constants
$(\frac12,\frac52,6)$. For all but finitely many $\fp$ one has $W=0$
and $Q=0$.
\end{theorem}

\begin{theorem}[Infinite places]\label{thm:arch}
Let $z_1,\ldots,z_n\in\C\setminus\{0\}$ be such that the $2n$ numbers
$\pm z_i$ are distinct. Put
\[
 W_{ij}=\log\frac{2\sqrt{|z_iz_j|}}{|z_i+z_j|}\quad(i\ne j),\qquad
 W_{ii}=0 .
\]
There is a matrix $Q\succeq0$ with
\[
 Q_{ij}=\log\Bigl|\frac{z_i+z_j}{z_i-z_j}\Bigr|\qquad(i\ne j)
\]
such that $(Q,1)$ is a certificate for $W$ with constants
$(\frac12,C,C)$, where $C$ is an absolute constant.
\end{theorem}

\subsection{Proof of Theorem~\ref{thm:angular} for algebraic coordinates}
Let $\cL$ consist of the embeddings $\sigma\ne\sigma_0$ and of the
finitely many primes $\fp$ at which the matrices $W_{\fp}$, $Q_{\fp}$
of Theorem~\ref{thm:finite} are not both zero, with the weights above.
At the omitted primes $W_{\fp}=0$ and $Q_{\fp}=0$, so they contribute
nothing to the matrices $\sum_\ell\mu_\ell W_\ell$ and
$\sum_\ell\mu_\ell Q_\ell$.
We take the certificates of Theorems~\ref{thm:finite} and \ref{thm:arch},
the latter applied at each embedding $\sigma$ to the points $z_i$ of
\eqref{eq:conj-param}. They have the common constants
$(\frac12,C_1,C_2)$ with $C_1=\max(\frac52,C)$ and $C_2=\max(6,C)$. We
verify the remaining hypotheses of Proposition~\ref{prop:abstract}.

\emph{The gap.} The first part of the hypothesis is
\eqref{eq:productW} together with $0\le F_{ij}\le f=bg$ and $b<1$. For
the second, we fix $i\ne j$ and apply \eqref{eq:product} to
$\alpha=c_{ij}/\Delta_{ij}$. At $\sigma_0$, $\log|\alpha|\ge g$, as we
saw at the beginning of this section. At an
embedding $\sigma\ne\sigma_0$, by \eqref{eq:conj-param} and
Theorem~\ref{thm:arch}, $\log|\sigma(\alpha)|=Q_\sigma(i,j)$. At a
finite prime, Theorem~\ref{thm:finite} gives
$Q_{\fp}(i,j)\le-\ord_{\fp}(\alpha)$; this holds at the omitted
primes too, where $Q_{\fp}=0$ while $\ord_{\fp}(\alpha)$ may be
negative. Summing over all finite primes on the right, we get
\begin{equation}\label{eq:gap}
 Q_{ij}=\sum_{\ell\in\cL}\mu_\ell Q_\ell(i,j)
 \le-\sum_{\fp}\log N\fp\,\ord_{\fp}(\alpha)
   +\sum_{\sigma\ne\sigma_0}\log|\sigma(\alpha)|
 =-\log|\alpha|\le-g .
\end{equation}

\emph{The dimension.} The cosines generate a torsion-free group of
rank $\rho$; we choose a basis $\gamma_1,\ldots,\gamma_\rho$ and write
$c_{ij}=\prod_k\gamma_k^{e_{ij,k}}$ with integers
$e_{ij,k}=e_{ji,k}$. The $\gamma_k$ are products and quotients of
cosines, so they lie in $L$, and for $i\ne j$
\[
 W_{\fp}(i,j)=\sum_{k=1}^\rho\ord_{\fp}(\gamma_k)\,e_{ij,k},\qquad
 W_\sigma(i,j)=\sum_{k=1}^\rho\bigl(-\log|\sigma(\gamma_k)|\bigr)\,e_{ij,k}.
\]
Thus every $W_\ell$ is a real linear combination of the $\rho$ fixed
integer matrices $[e_{ij,k}]_{i,j}$, taken with zero diagonal, and
$\dim\operatorname{span}\{W_\ell\}\le\rho$. This count keeps the
contribution of algebraic units, which have $\ord_{\fp}=0$ everywhere
but are seen at the infinite places. Finally $\rho\ge1$, because each
$c_{ij}$ with $i\ne j$ lies in $[\sqrt3/2,1)$ and so generates a group
of rank one.

Proposition~\ref{prop:abstract} gives $n\le28\,C_1C_2\,\rho^2$.

\subsection{Arbitrary real coordinates}
The passage from algebraic to arbitrary real directions must keep
every multiplicative relation among the cosines exactly; new relations
may appear, which only lowers the rank. The following elementary lemma
suffices; only finitely many relations are specialized.

\begin{lemma}[Finite exact specialization]\label{lem:specialization}
Let $x\in\R^m$, and let $H_1,\ldots,H_s$ be polynomials in $m$
variables with rational coefficients. Every neighborhood of $x$
contains a point $y$ with real algebraic coordinates such that, for
each $k$, the numbers $H_k(y)$ and $H_k(x)$ are both positive, both
negative, or both zero.
\end{lemma}
\begin{proof}
The field $K=\Q(x_1,\ldots,x_m)$ is finitely generated. We choose a
transcendence basis $t=(t_1,\ldots,t_d)$ of $K$ over $\Q$. If $d=0$,
the coordinates of $x$ are algebraic and $y=x$ works. Otherwise $K$ is
a finite separable extension of $\Q(t)$, so $K=\Q(t)(\alpha)$ for some
$\alpha\in K\subset\R$. Since $t$ is algebraically independent, we
identify $\Q(t)$ with the field $\Q(T)$ of rational functions in $d$
variables. Let $P(T,X)\in\Q(T)[X]$ be the monic minimal polynomial of
$\alpha$, and write $x_i=R_i(t,\alpha)$ with $R_i(T,X)\in\Q(T)[X]$.

For each $k$ with $H_k(x)=0$, the polynomial
$H_k(R_1(T,X),\ldots,R_m(T,X))\in\Q(T)[X]$ vanishes at $X=\alpha$, so
it equals $P(T,X)U_k(T,X)$ for some $U_k\in\Q(T)[X]$. Choose a nonzero
polynomial $B(T)\in\Q[T]$ such that all coefficients of $P$, of the
$R_i$, and of these $U_k$ belong to $\Q[T,B(T)^{-1}]$; then
$B(t)\ne0$ by algebraic independence. Since $\alpha$ is a simple root
of $P(t,X)$, this polynomial has opposite signs at $\alpha-\varepsilon$
and $\alpha+\varepsilon$ for every small $\varepsilon>0$. Fix such an
$\varepsilon$. For $q\in\Q^d$ sufficiently close to $t$ we have
$B(q)\ne0$, and $P(q,X)$ has the same signs at
$\alpha\pm\varepsilon$; by the intermediate value theorem it has a
real root $\beta$ with $|\beta-\alpha|<\varepsilon$. As $P(q,X)$ is
monic with rational coefficients, $\beta$ is algebraic. Put
$y_i=R_i(q,\beta)$; these numbers are real and algebraic.

Specializing the identities $H_k(R_1,\ldots,R_m)=PU_k$, which hold in
$\Q[T,B(T)^{-1}][X]$, at $T=q$ and $X=\beta$ gives $H_k(y)=0$ whenever
$H_k(x)=0$. The functions $R_i$ are continuous near $(t,\alpha)$, so
$y$ is as close to $x$ as we wish when $\varepsilon$ is small and $q$
is close to $t$, and then every nonzero sign is preserved by
continuity.
\end{proof}

\begin{proof}[Proof of Theorem~\ref{thm:angular}]
Let the $u_i$ be arbitrary unit vectors in the band. Among the pairs
of distinct indices we choose $p_1,\ldots,p_\rho$ such that
$\log c_{p_1},\ldots,\log c_{p_\rho}$ form a basis of the rational span
of the numbers $\log c_{ij}$, $i\ne j$. Clearing denominators, we find
for every $i\ne j$ integers $N_{ij}\ge1$ and $a_{ij,k}$ with
$N_{ij}\log c_{ij}=\sum_ka_{ij,k}\log c_{p_k}$, that is,
\[
 c_{ij}^{N_{ij}}\prod_{k:\,a_{ij,k}<0}c_{p_k}^{-a_{ij,k}}
   =\prod_{k:\,a_{ij,k}>0}c_{p_k}^{a_{ij,k}} .
\]
Each $c_{ij}=u_{i,1}u_{j,1}+u_{i,2}u_{j,2}$ is a polynomial in the $2n$
coordinates of the vectors, and so are both sides of these relations.
We apply Lemma~\ref{lem:specialization} to the point of $\R^{2n}$
formed by the coordinates and to the following polynomials: the
polynomials $u_{i,1}^2+u_{i,2}^2-1$ and the differences of the two
sides of the relations, which vanish at this point, and
\[
 c_{ij},\qquad1-c_{ij},\qquad4c_{ij}^2-3\qquad(i\ne j),
\]
which are positive there, except that $4c_{ij}^2-3$ may vanish. The
lemma provides unit vectors $u_1',\ldots,u_n'$ with real algebraic
coordinates whose dot products $c_{ij}'=u_i'\cdot u_j'$ satisfy the
same relations and the inequalities $0<c_{ij}'<1$ and
$4c_{ij}'^2\ge3$ for $i\ne j$; in particular the $u_i'$ are again in
the band. Since the $c_{ij}'$ are positive, we may take logarithms in
the relations: every $\log c_{ij}'$ is a rational combination of
$\log c_{p_1}',\ldots,\log c_{p_\rho}'$. Hence the multiplicative rank
$\rho'$ of the new cosines is at most $\rho$. The algebraic case
applies to the $u_i'$ and gives
$n\le28\,C_1C_2\,\rho'^2\le28\,C_1C_2\,\rho^2$.
\end{proof}

\begin{remark}[When the finite places suffice]\label{rem:rational}
The specialization is exact: an approximation of the coordinates would
in general destroy the multiplicative relations among the cosines. If
all $u_i$ are rational, then $L=\Q$ and the proof uses only
Theorem~\ref{thm:finite}, with the explicit bound
$n\le28\cdot\frac52\cdot6\,\rho^2=420\rho^2$. The same bound holds
whenever $L$ is totally real and $\sqrt3/2\le|\sigma(c_{ij})|<1$ for
every embedding $\sigma$ and all $i\ne j$. Indeed, we then take for
$\cL$ the finite primes only. With $d=[L:\Q]$, the product formula
gives $0\le-\sum_{\fp}\mu_{\fp}W_{\fp}(i,j)\le df$ and
$\sum_{\fp}\mu_{\fp}Q_{\fp}(i,j)\le-dg$ for $i\ne j$, and
Proposition~\ref{prop:abstract} applies with $dg$ in place of $g$.
This covers all directions of rational slope, because every embedding
then maps each $u_i$ to $\pm u_i$. Consequently, for point sets
$P\subset\Q^2$ the proof of Theorem~\ref{thm:main} uses only the
finite places.
\end{remark}

\begin{remark}[The infinite places are needed]\label{rem:infinite}
In general the infinite places cannot be dispensed with: the band
controls $|\sigma(c_{ij})|$ only at $\sigma_0$, and there are
configurations with $W_{\fp}=0$ and $Q_{\fp}=0$ at every finite prime. For a positive
integer $a$, the polynomial $x^{4a+1}-2x^{2a}+1$ has a root
$\gamma=\gamma_a\in(0,1)$, because it is positive at $0$ and vanishes
at $1$ with a positive derivative. Consider the three directions with
angles $0,\alpha,2\alpha$, where $\cos\alpha=\gamma^a$. Then
$\cos2\alpha=2\gamma^{2a}-1=\gamma^{4a+1}$, so the cosines generate a
group of rank one. Solving the quadratic equation for $\gamma^{2a}$
gives $\gamma^{-2a}=1+\sqrt{1-\gamma}$. Hence the numbers $\gamma_a$
are pairwise distinct, $\gamma_a\to1$, and $\cos\alpha\to1$, so for
large $a$ the configuration lies in the band. Each $\gamma_a$ is an
algebraic unit all of whose conjugates have modulus less than $3$.
Only finitely many algebraic integers of bounded degree have this
property, so the degree of $\gamma_a$ tends to infinity, and so does
the degree of $L$, which contains
$\gamma_a=\cos2\alpha/\cos^4\alpha$. Finally, all the cosines are
units, so $W_{\fp}=0$ at every finite prime; then $C=W_+=0$ in the
proof of Theorem~\ref{thm:finite}, there are no mixed orbits, and
$Q_{\fp}=0$ as well. For these configurations the sum on the
left of \eqref{eq:gap} comes entirely from the infinite places.
\end{remark}

\section{Finite places}\label{sec:finite}

In this section we prove Theorem~\ref{thm:finite}. The idea is that,
once the $u_i$ are scaled to primitive vectors $v_i$, the inequality
$\ord_{\fp}(v_i\cdot v_j)\ge k$ is a congruence between the reductions
of $v_i$ and $v_j$ modulo $\fp^k$, twisted by a rotation by a right
angle, and that congruences modulo increasing powers of $\fp$ organize
themselves into trees.

We fix a finite prime $\fp$ of $L$. Let $\cO\subset L$ be the
valuation ring of $\ord=\ord_{\fp}$, a discrete valuation ring, and
let $\pi$ be a uniformizer. Multiplying $u_i$ by a suitable power of
$\pi$, we obtain a \emph{primitive} vector $v_i=(x_i,y_i)\in\cO^2$,
that is, one with $\min(\ord x_i,\ord y_i)=0$. Put
\[
 d_i=\ord(x_i^2+y_i^2),\qquad V_{ij}=\ord(v_i\cdot v_j),\qquad
 D_{ij}=\ord\det(v_i,v_j)\quad(i\ne j).
\]
If $v_i=\pi^{m_i}u_i$, then $d_i=2m_i\ge0$ and, for $i\ne j$,
\begin{equation}\label{eq:normalize}
 \ord(c_{ij})=V_{ij}-\tfrac12(d_i+d_j),\qquad
 \ord(\Delta_{ij})=D_{ij}-\tfrac12(d_i+d_j).
\end{equation}
So $W_{ij}=V_{ij}-\frac12(d_i+d_j)$, and the gap inequality we have to
prove is $Q_{ij}\le D_{ij}-V_{ij}$.

For $k\ge0$ let $\cO_k=\cO/\pi^k\cO$, and let $[v]_k$ denote the class
of a primitive vector $v$ in the projective line over $\cO_k$, that
is, the reduction of $v$ modulo $\pi^k$ up to multiplication by units
of $\cO_k$; for $k=0$ the ring is zero and there is a single class.
Let $\iota[x:y]=[-y:x]$. It is an involution of each of these sets of
classes, and it commutes with reduction. The following three facts are
the whole input from arithmetic.

\begin{lemma}\label{lem:classes}
For all $i,j$ and $k\ge0$:
\begin{enumerate}
\item[(a)] $\ord(v_i\cdot v_j)\ge k$ if and only if
 $[v_j]_k=\iota[v_i]_k$;
\item[(b)] $\ord\det(v_i,v_j)\ge k$ if and only if $[v_j]_k=[v_i]_k$;
\item[(c)] $[v_i]_k$ is fixed by $\iota$ if and only if $k\le d_i$.
\end{enumerate}
\end{lemma}
\begin{proof}
(a) One coordinate of $v_i$ is a unit, say $x_i$. Over $\cO_k$ the
solutions of $x_iw_1+y_iw_2=0$ are $w_1=-x_i^{-1}y_iw_2$, so the
kernel of $w\mapsto v_i\cdot w$ is the free $\cO_k$-module generated
by $(-y_i,x_i)$. Thus $v_i\cdot v_j\equiv0\pmod{\pi^k}$ if and only if
$v_j\equiv r\,(-y_i,x_i)$ for some $r\in\cO_k$, and $r$ is a unit
because $v_j$ is primitive. This is $[v_j]_k=\iota[v_i]_k$.
(b) is the same argument for the form
$w\mapsto\det(v_i,w)=x_iw_2-y_iw_1$, whose kernel is generated by
$v_i$. (c) is (a) with $j=i$. Nothing here requires the residue
characteristic to be odd.
\end{proof}

\emph{The fixed tree.} We call a class \emph{fixed} if $\iota$ fixes
it. By (c), the classes $[v_i]_0,\ldots,[v_i]_{d_i}$ are fixed and
$[v_i]_k$ is not fixed for $k>d_i$. The fixed classes, with the
reduction maps as parent relation and the single level-$0$ class as
root, form a rooted tree. Let $t_i$ be the node $[v_i]_{d_i}$, the end
of the \emph{fixed history} of $i$. By (b), $[v_i]_k=[v_j]_k$ exactly
for $k\le D_{ij}$, so the deepest common node of the two histories has
depth $B_{ij}=\min(d_i,d_j,D_{ij})$, and the tree distance between
$t_i$ and $t_j$ is $(d_i-B_{ij})+(d_j-B_{ij})$. We define
\[
 K_{ij}=\tfrac12(d_i+d_j)-B_{ij}=\tfrac12\,d_{\rm tree}(t_i,t_j)
 \quad(i\ne j),\qquad K_{ii}=0 .
\]
Half of a tree metric is a pseudometric. It is also conditionally
negative semidefinite. Indeed,
$d_{\rm tree}(t_i,t_j)=\sum_e|\one_{S_e}(i)-\one_{S_e}(j)|$, where
$e$ runs over the edges of the tree and $S_e$ is the set of indices
whose history passes through $e$, and for $\one^Tv=0$ one has
\[
 \sum_{i,j}v_iv_j\bigl|\one_S(i)-\one_S(j)\bigr|
 =-2\Bigl(\sum_{i\in S}v_i\Bigr)^2\le0 .
\]

\emph{Mixed orbits and the signed forest.} At a level $k$, we call an
orbit $\{s,\iota s\}$ of $\iota$ with $s\ne\iota s$ \emph{mixed} if
both $s$ and $\iota s$ are classes of some $v_i$. Each mixed orbit
gives a \emph{node} $U=\{i:[v_i]_k\in\{s,\iota s\}\}$ of weight $1$;
equal index sets arising at different levels are merged, as in
Section~\ref{sec:budgets}, with their weights added. Since reduction
commutes with $\iota$, a mixed orbit at level $k+1$ reduces onto an
orbit at level $k$. If that orbit is not a fixed class, it is again
mixed, and its node contains the node at level $k+1$; otherwise we
call the node at level $k+1$ a \emph{root}. Nodes at one level are
disjoint, so the family of all nodes is laminar, and it is finite
because a mixed orbit at level $k$ requires $k\le V_{ij}$ for some
$i\ne j$. We orient each root by declaring one of its two classes
positive, and transmit the orientation to descendants: the class
reducing to the positive class is positive. This defines a sign
$\epsilon_i$ for every index that lies in some node, constant along
all nodes containing $i$; indices in no node receive $\epsilon_i=+1$
and play no role. We now have a signed forest in the sense of
Section~\ref{sec:budgets}, with matrices $M$, $Q$, and $C$. Let
$R=M-C$ be the same-sign part of $M$, so that $Q=R-C$.

\begin{lemma}\label{lem:levels}
For $i\ne j$:
\begin{enumerate}
\item[(i)] $V_{ij}=B_{ij}+C_{ij}$;
\item[(ii)] $R_{ij}+B_{ij}\le D_{ij}$;
\item[(iii)] if $C_{ij}>0$, then $d_i=d_j$ and $t_i=t_j$, so
 $K_{ij}=0$;
\item[(iv)] all indices of one root have the same fixed endpoint
 $t_i$.
\end{enumerate}
\end{lemma}
\begin{proof}
By Lemma~\ref{lem:classes}(a), $V_{ij}$ is the number of levels
$k\ge1$ at which $[v_j]_k=\iota[v_i]_k$. Suppose this holds at the
level $k$. If $k\le d_j$, then $[v_j]_k$ is fixed, so
$[v_i]_k=\iota[v_j]_k=[v_j]_k$ is fixed too and $k\le d_i$;
symmetrically $k\le d_i$ forces $k\le d_j$. Hence either
$k\le\min(d_i,d_j)$, in which case the condition is equivalent to
$[v_i]_k=[v_j]_k$ and holds exactly for $k\le B_{ij}$; or
$k>\max(d_i,d_j)$, in which case both classes are not fixed, the orbit
$\{[v_i]_k,[v_j]_k\}$ is mixed, and $i,j$ lie in its node with
opposite signs. The levels of the second kind are counted exactly by
$C_{ij}$. This is (i).

The levels counted by $R_{ij}$ have $[v_i]_k=[v_j]_k$ not fixed, hence
$k>\max(d_i,d_j)\ge B_{ij}$ and $k\le D_{ij}$; the levels counted by
$B_{ij}$ are at most $\min(d_i,d_j)$ and at most $D_{ij}$. The two
sets of levels are disjoint subsets of $\{1,\ldots,D_{ij}\}$, which is
(ii).

For (iii), let $k$ be a level with $[v_j]_k=\iota[v_i]_k$ and
$k>\max(d_i,d_j)$. If $d_i<d_j$, we reduce to the level
$m=d_i+1\le d_j$: there $[v_j]_m$ is fixed and $[v_j]_m=\iota[v_i]_m$,
so $[v_i]_m=[v_j]_m$ is fixed, contradicting $m>d_i$. Hence
$d_i=d_j=d$, and reducing to any level $m\le d$ gives
$[v_i]_m=\iota[v_j]_m=[v_j]_m$, so the two histories coincide.

For (iv), a root at the level $k_0$ has a fixed parent class at the
level $k_0-1$ and classes that are not fixed at the level $k_0$, so
every index $i$ in it has $d_i=k_0-1$ and the same class
$[v_i]_{k_0-1}$.
\end{proof}

\begin{proof}[Proof of Theorem~\ref{thm:finite}]
By \eqref{eq:normalize} and Lemma~\ref{lem:levels}(i),
$W_{ij}=C_{ij}+B_{ij}-\frac12(d_i+d_j)=C_{ij}-K_{ij}$. By (iii), $C$
and $K$ have disjoint supports, so $C=W_+$ and $K=(-W)_+$, and $K$ is
a pseudometric. Moreover $Q=\diag(\epsilon)M\diag(\epsilon)\succeq0$,
and by (ii) and (i)
\[
 Q_{ij}=R_{ij}-C_{ij}\le D_{ij}-B_{ij}-C_{ij}=D_{ij}-V_{ij}
 =\ord(\Delta_{ij})-\ord(c_{ij}).
\]
Next, $W+\tfrac12Q=C-K+\tfrac12(R-C)=\tfrac12M-K$ off the diagonal,
and on the diagonal both sides equal $\frac12M_{ii}$. Since
$M\succeq0$ and $-K$ is positive semidefinite on $\one^\perp$, we get
$W+\frac12Q\succeq0$ on $\one^\perp$, which is \eqref{eq:cert-pos}.

For the two estimates we apply Lemma~\ref{lem:projection} with
$X=[n]$, $\pi$ the identity, and $m=1$. Its hypothesis holds with
equality: two indices of opposite sign in a common root have
$C_{ij}>0$, hence $K_{ij}=0$ by (iii) and $W_{ij}=C_{ij}$. Two indices
of the same sign in a common root have $C_{ij}=0$ and, by (iv),
$K_{ij}=0$, so $W_{ij}=0$ and $H=0$. Every node is mixed, so
$k_U\ge2$ for all nodes and $\sum_{k_U\ge2}w_Uk_U=\tr Q$. Thus
\eqref{eq:proj-trace} is
$\tr Q\le\frac12\one^TQ\one+\frac52\,\mm(W)$, and
\eqref{eq:proj-mass} is
$\sum_{i,j}C_{ij}\le2Z(W)+\frac12\one^TQ\one$, whence
\[
 \sum_{i,j}K_{ij}+3\sum_{i,j}W_{ij}
 =3\sum_{i,j}C_{ij}-2\sum_{i,j}K_{ij}
 \le3\sum_{i,j}C_{ij}\le6\bigl(\one^TQ\one+Z(W)\bigr).
\]
By Lemma~\ref{lem:spread}, $(Q,0)$ is a certificate with constants
$(\frac12,\frac52,6)$.

Finally, for all but finitely many $\fp$ all coordinates
$u_{i,1},u_{i,2}$ are integral and all $c_{ij}$ with $i\ne j$ are
units at $\fp$. Since $u_{i,1}^2+u_{i,2}^2=1$, each $u_i$ is then
primitive, so $v_i=u_i$, $d_i=0$, and $V_{ij}=0$. Thus $W=0$, no
level $k\ge1$ has $[v_j]_k=\iota[v_i]_k$, there are no mixed orbits,
and $Q=0$.
\end{proof}

Apart from Lemma~\ref{lem:classes}, the proof is combinatorial: it
uses only that the classes at successive levels form nested partitions
with an involution that commutes with reduction. The construction is
the one of the Lean proof \cite{signedlaminar} of Erd\H{o}s
problem~126, with the involution $x\mapsto-x$ on residue classes of
integers replaced by the rotation $\iota$ on the projective line over
$\cO_k$. There the fixed classes are those with $2x\equiv0$; here they
are the isotropic directions modulo $\pi^k$, and the class of $v_i$
is isotropic exactly up to the level $d_i$.

\section{Infinite places: a random grid}\label{sec:grid}

In this section we prove Theorem~\ref{thm:arch}. Throughout,
$z_1,\ldots,z_n\in\C\setminus\{0\}$ are such that the $2n$ points
$\pm z_i$ are distinct, and $W$ is as in Theorem~\ref{thm:arch}. Let
$X$ be the set of the $2n$ \emph{signed points}, with sign
$\epsilon=+1$ at $z_i$ and $\epsilon=-1$ at $-z_i$, and let
$\pi(\pm z_i)=i$. We do at an infinite place what
Section~\ref{sec:finite} does at a finite one: the cells of a random
dyadic grid in the plane take the place of the residue classes modulo
$\fp^k$, and $x\mapsto-x$ takes the place of $\iota$. After averaging
over the grid, common membership in a cell represents the logarithm
exactly, so the correction matrix is an expected sum of squares over
cells, and both positivity statements hold by construction. Since
$x\mapsto-x$ does not permute the cells, we cut the forest at Whitney
scale; this produces the linear trace defect $\delta=1$.

Put $\lambda_i=\log|z_i|$ and $K_{ij}=\frac12|\lambda_i-\lambda_j|$.
We shall use two elementary facts repeatedly. First, for all $i,j$,
including $i=j$,
\begin{equation}\label{eq:W-all}
 2W_{ij}=-2\log|z_i+z_j|+\log|2z_i|+\log|2z_j| .
\end{equation}
Second, $W$ splits as a nonnegative matrix minus $K$: for $i\ne j$,
\begin{equation}\label{eq:split}
 W_{ij}=Y_{ij}-K_{ij},\qquad
 Y_{ij}:=\log\frac{2\max(|z_i|,|z_j|)}{|z_i+z_j|}\ge0 ,
\end{equation}
because $\sqrt{|z_iz_j|}=\max(|z_i|,|z_j|)\,e^{-K_{ij}}$ and
$|z_i+z_j|\le2\max(|z_i|,|z_j|)$. In particular $K\ge(-W)_+$, and $K$,
being half a metric on the real line, is a pseudometric.

\subsection{A random grid}
Let $\tau$ be uniform on $[0,\log2)$ and put $s_k=e^\tau2^k$ for
$k\in\Z$. Choose independent uniform vectors $\beta_j\in\{0,1\}^2$,
$j\in\Z$, and offsets $o_k=e^\tau\sum_{j<k}2^j\beta_j$. The
\emph{cells of scale $s_k$} are the half-open squares
$o_k+s_k\bigl(\gamma+[0,1)^2\bigr)$, $\gamma\in\Z^2$. Since
$o_{k+1}-o_k=s_k\beta_k$, each cell of scale $s_{k+1}$ is the union of
four cells of scale $s_k$; and
$o_k/s_k=\sum_{j<k}2^{j-k}\beta_j$ has independent uniform binary
digits, so $o_k$ is uniform modulo $s_k$. Finally we rotate the whole
grid about the origin by an independent uniform angle. For two points
at distance $r$, conditionally on $\tau$, the probability that they
lie in one cell of scale $s_k$ is $F(r/s_k)$, where
\[
 F(v)=\frac1{2\pi}\int_0^{2\pi}
 (1-|v\cos\vartheta|)_+(1-|v\sin\vartheta|)_+\,d\vartheta .
\]
Indeed, for a fixed direction $\vartheta$ of their difference, the
uniform offset separates them in the first coordinate with probability
$\min(1,|r\cos\vartheta|/s_k)$ and independently in the second with
probability $\min(1,|r\sin\vartheta|/s_k)$. Clearly $0\le F\le1$, and
$F(v)=0$ for $v\ge\sqrt2$. Since
$(1-\alpha)_+(1-\alpha')_+\ge1-\alpha-\alpha'$ for $\alpha,\alpha'\ge0$, and
$|\cos\vartheta|+|\sin\vartheta|\le\sqrt2$,
\begin{equation}\label{eq:F-lower}
 F(v)\ge1-2v\qquad(v\ge0).
\end{equation}
The logarithmic phase $\tau$ turns sums over scales into integrals: if
$f\ge0$ is measurable, or if $\int_0^\infty|f(s)|\,ds/s<\infty$, then
\begin{equation}\label{eq:phase}
 (\log2)\,\EE\sum_{k\in\Z}f(s_k)
 =\int_0^{\log2}\sum_{k\in\Z}f(e^{\tau+k\log2})\,d\tau
 =\int_0^\infty f(s)\,\frac{ds}{s}.
\end{equation}

\begin{lemma}[The grid represents the logarithm]\label{lem:grid}
There is an absolute constant $c_F$ such that for $S\ge r>0$,
\begin{equation}\label{eq:trunc}
 \int_0^SF(r/s)\,\frac{ds}{s}=\log S-\log r+c_F+\eta,
 \qquad0\le\eta\le\frac{2r}S .
\end{equation}
Consequently, for $r,r'>0$,
\begin{equation}\label{eq:diff}
 \int_0^\infty\bigl(F(r/s)-F(r'/s)\bigr)\,\frac{ds}{s}=\log\frac{r'}{r},
\end{equation}
and this integral converges absolutely.
\end{lemma}
\begin{proof}
Put $G=1-F$. By \eqref{eq:F-lower}, $0\le G(v)\le\min(1,2v)$, and
$G(v)=1$ for $v\ge\sqrt2$. As $F(r/s)=0$ for $s\le r/\sqrt2$, the
substitution $v=r/s$ gives
\[
 \int_0^SF(r/s)\,\frac{ds}{s}
 =\int_{r/\sqrt2}^S\frac{ds}{s}-\int_{r/S}^{\sqrt2}G(v)\,\frac{dv}{v}
 =\log S-\log r+c_F+\int_0^{r/S}G(v)\,\frac{dv}{v},
\]
where $c_F=\log\sqrt2-\int_0^{\sqrt2}G(v)\,dv/v$ is finite because
$G(v)\le2v$. The last integral lies between $0$ and $2r/S$. This is
\eqref{eq:trunc}. The integrand of \eqref{eq:diff} vanishes for
$s\le\min(r,r')/\sqrt2$ and is at most $2\max(r,r')/s$ in absolute
value, so it is absolutely integrable. Subtracting \eqref{eq:trunc}
for $r$ and for $r'$ and letting $S\to\infty$ gives \eqref{eq:diff}.
\end{proof}

\subsection{The correction matrix}
For a cell $A$ put $k_A=|A\cap X|$, and define
$\chi_A,\psi_A\in\R^n$ by
\[
 \chi_A(i)=\one_A(z_i)-\one_A(-z_i),\qquad
 \psi_A(i)=\one_A(z_i)+\one_A(-z_i).
\]
We call $A$ \emph{occupied} if $k_A\ge2$, and define
\begin{equation}\label{eq:Qdef}
 Q=I+\frac{\log2}{2}\,\EE\sum_{A\text{ occupied}}\chi_A\chi_A^T,
 \qquad E=\one^TQ\one,
\end{equation}
the sum running over the occupied cells of all scales. Its entries are
finite. Indeed, let $r_i>0$ be the distance from $z_i$ to the nearest
other signed point. An occupied cell meeting $\{z_i,-z_i\}$ has side
at least $r_i/\sqrt2$. At each scale at most two cells meet
$\{z_i,-z_i\}$, and $\chi_A(i)\ne0$ only when these are two different
cells, an event of probability $1-F(2|z_i|/s)\le4|z_i|/s$. By
\eqref{eq:phase},
\[
 \EE\sum_{A\text{ occupied}}|\chi_A(i)|
 \le\frac2{\log2}\int_{r_i/\sqrt2}^\infty
 \min\Bigl(1,\frac{4|z_i|}{s}\Bigr)\frac{ds}{s}<\infty,
\]
and $|\chi_A(i)\chi_A(j)|\le|\chi_A(i)|$.

\begin{lemma}[Kernel identities]\label{lem:kernel}
The matrix $Q$ of \eqref{eq:Qdef} has the following properties.
\begin{enumerate}
\item[(a)] $Q\succeq I$; in particular $E\ge n$.
\item[(b)] $Q_{ij}=\log\bigl|\frac{z_i+z_j}{z_i-z_j}\bigr|$ for
 $i\ne j$.
\item[(c)] $W+\frac12Q\succeq0$ on $\one^\perp$.
\end{enumerate}
\end{lemma}
\begin{proof}
(a) The expectation in \eqref{eq:Qdef} is an average of positive
semidefinite matrices.

(b) Let $i\ne j$. A cell containing two of the four distinct points
$\pm z_i,\pm z_j$ is occupied, so the restriction to occupied cells
does not affect the product
\[
 \chi_A(i)\chi_A(j)=\one_A(z_i)\one_A(z_j)+\one_A(-z_i)\one_A(-z_j)
 -\one_A(z_i)\one_A(-z_j)-\one_A(-z_i)\one_A(z_j).
\]
Conditionally on $\tau$, the expected sum of this product over the
cells of scale $s$ is $2F(|z_i-z_j|/s)-2F(|z_i+z_j|/s)$. By
\eqref{eq:phase} and \eqref{eq:diff},
\[
 Q_{ij}=\int_0^\infty\Bigl(F\bigl(\tfrac{|z_i-z_j|}{s}\bigr)
 -F\bigl(\tfrac{|z_i+z_j|}{s}\bigr)\Bigr)\frac{ds}{s}
 =\log\frac{|z_i+z_j|}{|z_i-z_j|}.
\]

(c) For $S>0$ let $Q_S$ and $P_S$ be $\log2$ times the expected sums
of $\chi_A\chi_A^T$ and of $\psi_A\psi_A^T$ over the occupied cells of
side at most $S$. Then $P_S\succeq0$, and $Q_S\to2(Q-I)$ entrywise as
$S\to\infty$, by the integrable bound above. For all $i,j$, including
$i=j$,
\[
 \bigl(\psi_A\psi_A^T-\chi_A\chi_A^T\bigr)_{ij}
 =2\cdot\one_A(z_i)\one_A(-z_j)+2\cdot\one_A(-z_i)\one_A(z_j),
\]
and a cell containing $z_i$ and $-z_j$ is occupied. Both pairs of
points are at distance $|z_i+z_j|$. Hence, by \eqref{eq:phase} and
\eqref{eq:trunc}, for $S\ge\max_{i,j}|z_i+z_j|$,
\[
 (P_S-Q_S)_{ij}=4\int_0^SF\bigl(\tfrac{|z_i+z_j|}{s}\bigr)\frac{ds}{s}
 =-4\log|z_i+z_j|+4(\log S+c_F)+\eta_{ij},
 \qquad0\le\eta_{ij}\le\frac{8|z_i+z_j|}{S}.
\]
Let $\xi\in\one^\perp$. A constant matrix and matrices of the form
$\one c^T+c\one^T$ with $c\in\R^n$ vanish on $\xi$, so \eqref{eq:W-all} gives
$4\xi^TW\xi=-4\sum_{i,j}\xi_i\xi_j\log|z_i+z_j|$, and therefore
\[
 4\xi^TW\xi+\xi^TQ_S\xi=\xi^TP_S\xi-\sum_{i,j}\xi_i\xi_j\eta_{ij}
 \ge-\sum_{i,j}|\xi_i\xi_j|\eta_{ij}\longrightarrow0
 \qquad(S\to\infty).
\]
Thus $4\xi^TW\xi+2\xi^T(Q-I)\xi\ge0$, which is stronger than (c).
\end{proof}

\begin{remark}[Comparison with the finite places]\label{rem:partition}
For $S>0$ and $i\ne j$, define the truncated common-cell counts
\[
 V_{ij}(S)=\int_0^SF\Bigl(\frac{|z_i+z_j|}{s}\Bigr)\frac{ds}{s},\qquad
 D_{ij}(S)=\int_0^SF\Bigl(\frac{|z_i-z_j|}{s}\Bigr)\frac{ds}{s},\qquad
 d_i(S)=\int_0^SF\Bigl(\frac{2|z_i|}{s}\Bigr)\frac{ds}{s}.
\]
By \eqref{eq:phase} these are $\log2$ times the expected numbers of
cells of side at most $S$ containing $z_i$ and $-z_j$, respectively
$z_i$ and $z_j$, respectively $z_i$ and $-z_i$. Lemma~\ref{lem:grid}
gives
\[
 W_{ij}=\lim_{S\to\infty}
       \Bigl(V_{ij}(S)-\frac{d_i(S)+d_j(S)}2\Bigr),\qquad
 Q_{ij}=\lim_{S\to\infty}\bigl(D_{ij}(S)-V_{ij}(S)\bigr),
\]
in parallel with the formulas $W_{ij}=V_{ij}-\frac12(d_i+d_j)$ and
$Q_{ij}\le D_{ij}-V_{ij}$ of Section~\ref{sec:finite}. The analogy
has limits. At a finite place the correction satisfies only an
inequality, the planar diagonal is defined separately by
\eqref{eq:Qdef}, and the planar splitting $W=Y-K$ does not assert
$Y=W_+$. The two constructions furnish the same kind of certificate,
although their underlying partitions differ.
\end{remark}

\subsection{The Whitney forest}
Fix $a_0=1/100$. We call a cell $A$ \emph{admissible} if
$\side(A)\le a_0\dist(A,0)$. A subcell of an admissible cell is
admissible. Arbitrarily small cells about a nonzero point are
admissible, whereas a cell containing $x$ with side greater than
$a_0|x|$ is not; thus the maximal admissible cells, the \emph{Whitney
cells}, partition the punctured plane. For $x\ne0$ let $L_x$ be the
side of its Whitney cell. Then
\begin{equation}\label{eq:root}
 b_0|x|<L_x\le a_0|x|,\qquad b_0=\frac{a_0}{2+2\sqrt2a_0}.
\end{equation}
The upper bound is admissibility. The parent cell, of side $2L_x$, is
not admissible, and its distance from the origin is at least
$|x|-2\sqrt2L_x$; this gives the lower bound. An admissible cell
contains no pair $z_i,-z_i$, since its diameter is at most
$\sqrt2a_0|x|<2|x|$ for each of its points $x$.

The \emph{nodes} are the occupied admissible cells, each with weight
$w=\log2$. Their number is finite, because cells of side less than
$\min_ir_i/\sqrt2$ are not occupied. Nodes are nested or disjoint, so
with the signs $\epsilon$ they form a signed forest $\mathcal F$ on
$X$ in the sense of Section~\ref{sec:budgets}; its roots are the
Whitney cells containing at least two signed points. For signed points
$x\ne y$ let $L^\omega(x,y)$ be the total weight of the nodes
containing both; for points of opposite signs this is the entry
$C_{xy}$ of the opposite-sign part of $\mathcal F$. If $x,y$ lie in a
common Whitney cell of side $L$ and their smallest common cell has
side $L'$, the nodes containing both are the cells of sides
$L',2L',\ldots,L$, so
\begin{equation}\label{eq:depth}
 L^\omega(x,y)=\log\frac{2L}{L'};
\end{equation}
otherwise $L^\omega(x,y)=0$. We write
\[
 \cN=w\sum_{A}k_A,\qquad
 \cD=w\sum_{A}d_A^2,\qquad
 \cB=2w\sum_Aa_Ab_A,
\]
the sums running over the nodes, where $a_A,b_A$ count the positive
and negative points of $A$ and $d_A=a_A-b_A$. In the
notation of Lemma~\ref{lem:forest}(i), applied to $\mathcal F$, these
are $\sum_Uw_Uk_U$, $\sum_Uw_Ud_U^2$, and $\sum_{x,y}C_{xy}$; they depend
on the outcome of the grid.

\begin{lemma}[Forest and grid]\label{lem:shared}
$\EE\cD\le2(E-n)$ and $\EE\cN\ge2\tr Q-Cn$.
\end{lemma}
\begin{proof}
A node contains at most one of $z_i,-z_i$, so
$k_A=\sum_i\chi_A(i)^2$ and $d_A=\one^T\chi_A$. Nodes are occupied
cells, and all terms are nonnegative; hence
\[
 \cD\le w\sum_{A\text{ occupied}}(\one^T\chi_A)^2,
\]
whose expectation is $2\,\one^T(Q-I)\one=2(E-n)$ by \eqref{eq:Qdef}.
In the same way, since the occupied admissible cells are exactly the
nodes,
\[
 2\tr(Q-I)-\EE\cN
 =w\,\EE\sum_{\substack{A\text{ occupied}\\A\text{ not admissible}}}
   \sum_i\chi_A(i)^2
 \le w\sum_{x\in X}
   \EE\,\#\{A\ni x:A\text{ not admissible},\ -x\notin A\},
\]
because $\chi_A(i)^2=1$ means that $A$ contains exactly one of the two
points $\pm z_i$. Fix $x\in X$. The cells containing $x$ that are not
admissible are those of sides $2^jL_x$, $j\ge1$. By \eqref{eq:root},
fewer than $\log_2(4/b_0)$ of them have side at most $4|x|$. The cell
of $x$ at a scale $s_k>4|x|$ fails to contain $-x$ with probability
$1-F(2|x|/s_k)\le4|x|/s_k$ by \eqref{eq:F-lower}, and
$\sum_{k:\,s_k>4|x|}4|x|/s_k\le2$. So each expectation on the right is
at most $\log_2(4/b_0)+2$, and
$\EE\cN\ge2\tr Q-2n-2wn(\log_2(4/b_0)+2)$.
\end{proof}

\begin{lemma}[Forest and $W$]\label{lem:compare}
Let $i\ne j$.
\begin{enumerate}
\item[(i)] If $z_i$ and $-z_j$ lie in a common Whitney cell, then
 $0<L^\omega(z_i,-z_j)\le W_{ij}$.
\item[(ii)] If $z_i$ and $z_j$, or $-z_i$ and $-z_j$, lie in a common
 Whitney cell, then $W_{ij}\le c_0:=-\tfrac12\log(1-a_0^2/2)$.
\item[(iii)] $Y_{ij}\le\EE L^\omega(z_i,-z_j)+c_1$ with
 $c_1=\log(2/b_0)+5\log2$.
\end{enumerate}
\end{lemma}
\begin{proof}
(i) By \eqref{eq:depth}, $L^\omega(z_i,-z_j)=\log(2L/L')>0$. The two
points lie in a cell of side $L'$, so $|z_i+z_j|\le\sqrt2L'$, and
$L\le a_0\min(|z_i|,|z_j|)$ by \eqref{eq:root}. Therefore
\[
 \log\frac{2L}{L'}
 \le\log\frac{2\sqrt2a_0\min(|z_i|,|z_j|)}{|z_i+z_j|}
 \le\log\frac{2\sqrt{|z_iz_j|}}{|z_i+z_j|}=W_{ij}.
\]

(ii) Now $|z_i-z_j|\le\sqrt2a_0\min(|z_i|,|z_j|)$, so
$|z_i-z_j|^2\le2a_0^2|z_iz_j|$. The identity
$|z_i+z_j|^2=2|z_i|^2+2|z_j|^2-|z_i-z_j|^2\ge4|z_iz_j|-|z_i-z_j|^2$
gives $e^{-2W_{ij}}=|z_i+z_j|^2/(4|z_iz_j|)\ge1-a_0^2/2$.

(iii) By symmetry we may assume $|z_i|\ge|z_j|$. Put $x=z_i$,
$y=-z_j$, and $d=|x-y|=|z_i+z_j|$. Then
$Y_{ij}=\log(2|x|/d)=\log(b_0|x|/d)+\log(2/b_0)$. If $d\ge b_0|x|$,
the claim holds since $L^\omega\ge0$. Let $d<b_0|x|$. A cell containing
$x$ of side at most $b_0|x|<L_x$ lies in the Whitney cell of $x$, so
it is admissible; if it also contains $y$, it is a node. Hence
$L^\omega(x,y)$ is at least $\log2$ times the number of scales
$s_k\in[d,b_0|x|]$ at which $x$ and $y$ share a cell. For every $\tau$
there are at least $\log_2(b_0|x|/d)-1$ scales in this interval, and
at the scale $s_k$ the two points share a cell with probability at
least $1-2d/s_k$ by \eqref{eq:F-lower}. Since
$\sum_{k:\,s_k\ge d}2d/s_k\le4$,
\[
 \EE L^\omega(x,y)\ge(\log2)\bigl(\log_2(b_0|x|/d)-5\bigr)
 =\log\frac{b_0|x|}{d}-5\log2 .
\]
This proves (iii).
\end{proof}

\subsection{Opposite mass and root occupancy}
Let $\cS=\sum_Rk_R^2$, summed over all Whitney cells $R$ containing a
signed point, including those with a single one. Thus $\cS$ is the
number of ordered pairs of signed points lying in a common Whitney
cell.

\begin{lemma}\label{lem:occupancy}
$\EE\cB+\EE\cS\le C(E+Z)$, where $Z=Z(W)$. For every fixed $\kappa>0$
and every outcome of the grid,
\begin{equation}\label{eq:near}
 \#\{(i,j):|\lambda_i-\lambda_j|\le\kappa\}\le C_\kappa\,\cS.
\end{equation}
\end{lemma}
\begin{proof}
We apply Lemma~\ref{lem:projection} to the forest $\mathcal F$ on $X$,
the map $\pi$, and $m=2$. Labels of opposite signs in one root are
$z_i$ and $-z_j$ with $i\ne j$, so the hypothesis of that lemma is
Lemma~\ref{lem:compare}(i). Labels of equal signs in one root
contribute at most $c_0$ each to $H$ by Lemma~\ref{lem:compare}(ii),
and nothing when they coincide; there are at most $\cS$ such ordered
pairs. Thus $H\le c_0\cS$, and \eqref{eq:proj-mass} gives, for every
outcome,
\begin{equation}\label{eq:mass}
 \cB\le8Z+\tfrac12\cD+2c_0\cS.
\end{equation}
If a node contains $p$ positive and $q$ negative labels, then
$(p+q)^2=(p-q)^2+4pq$, and the node contributes $w(p-q)^2$ to $\cD$
and $2wpq$ to $\cB$. A Whitney cell with $k_R\ge2$ is a node, and at
most $2n$ Whitney cells have $k_R=1$. Hence, using \eqref{eq:mass},
\[
 w\cS\le\cD+2\cB+2wn
 \quad\Longrightarrow\quad
 (w-4c_0)\,\cS\le2\cD+16Z+2wn.
\]
Since $4c_0<w$ for $a_0=1/100$, both $\cS$ and, by \eqref{eq:mass},
$\cB$ are at most $C(\cD+Z+n)$. We take expectations and use
Lemma~\ref{lem:shared} and $E\ge n$.

For the bound \eqref{eq:near} put
$\nu_h=\#\{i:h\le\lambda_i<h+1\}$ for $h\in\Z$. A Whitney cell
containing a point $y$ with $e^h\le|y|<e^{h+1}$ has area greater than
$b_0^2e^{2h}$ by \eqref{eq:root} and lies in the disc of radius
$e^{h+1}(1+\sqrt2a_0)$. Whitney cells are disjoint, so at most an
absolute number $M_0$ of them contain such a point. The moduli of the
points of one Whitney cell lie within a factor
$(1+\sqrt2a_0)/(1-\sqrt2a_0)<e$, so each Whitney cell meets at most
two of these annuli. Since the positive copy $z_i$ of each index
counted by $\nu_h$ lies in one of at most $M_0$ cells, Cauchy--Schwarz
gives $\nu_h^2\le M_0\sum k_R^2$ over these cells, and therefore
$\sum_h\nu_h^2\le2M_0\,\cS$. Pairs with
$|\lambda_i-\lambda_j|\le\kappa$ have annulus numbers differing by at
most $\lceil\kappa\rceil+1$, so their number is at most
$(2\lceil\kappa\rceil+3)\sum_h\nu_h^2$, again by Cauchy--Schwarz. This
proves \eqref{eq:near}.
\end{proof}

\subsection{Proof of Theorem~\ref{thm:arch}}
Lemma~\ref{lem:kernel} gives $Q\succeq0$, the stated off-diagonal
entries, and \eqref{eq:cert-pos}. It remains to prove the trace
estimate \eqref{eq:cert-trace} and the joint estimate
\eqref{eq:cert-joint} with $\delta=1$.

\emph{The trace.} Inequality \eqref{eq:proj-trace} with $m=2$, whose
hypothesis is Lemma~\ref{lem:compare}(i), gives
$\cN\le\frac12\cD+\frac{15}{2}\,\mm(W)$ for every outcome. Taking
expectations and using Lemma~\ref{lem:shared},
\[
 2\tr Q-Cn\le\EE\cN\le\tfrac12\EE\cD+\tfrac{15}{2}\,\mm(W)
 \le E+\tfrac{15}{2}\,\mm(W).
\]
This is \eqref{eq:cert-trace} with $\theta=\frac12$ and $\delta=1$.

\emph{The joint estimate.} By \eqref{eq:split} and
Lemma~\ref{lem:compare}(iii), for $i\ne j$,
\[
 K_{ij}+1+3W_{ij}=3Y_{ij}-2K_{ij}+1
 \le3\,\EE L^\omega(z_i,-z_j)+\bigl(1+3c_1-2K_{ij}\bigr).
\]
The bracket is at most $0$ when $|\lambda_i-\lambda_j|\ge\kappa_0$,
where $\kappa_0:=1+3c_1$, and at most $1+3c_1$ otherwise. For $i=j$
the left side equals $1$. Every pair of signed points of opposite sign
is $(z_i,-z_j)$ or $(-z_i,z_j)$ for exactly one ordered pair $(i,j)$,
and $L^\omega(z_i,-z_i)=0$; hence
$\sum_{i,j}L^\omega(z_i,-z_j)=\cB/2$. Summing over all ordered pairs
and applying Lemma~\ref{lem:occupancy} with $\kappa=\kappa_0$,
\[
 \sum_{i,j}K_{ij}+n^2+3\sum_{i,j}W_{ij}
 \le\tfrac32\,\EE\cB
   +(1+3c_1)\,\#\{(i,j):|\lambda_i-\lambda_j|\le\kappa_0\}
 \le\tfrac32\,\EE\cB+C\,\EE\cS\le C(E+Z).
\]
Since $K$ is a pseudometric with $K\ge(-W)_+$, Lemma~\ref{lem:spread}
turns this into \eqref{eq:cert-joint} with $\delta=1$. Thus $(Q,1)$ is
a certificate for $W$ with constants $(\frac12,C,C)$.
\qed

\section{Proof of Theorem~\ref{thm:main}}\label{sec:main}

Let $P_0\subset\R^2$ be finite with $N_0=|P_0|\ge2$. As in
Section~\ref{sec:reduction}, there is $P\subset P_0\setminus\{0\}$
contained in a sector of angle $\pi/6$ with
$N=|P|\ge(N_0-1)/12\ge N_0/24$ and $\DotSet(P)\subset\DotSet(P_0)$.
Let $t=|\DotSet(P)|$, and let $D$ be the number of rays meeting $P$.
Lemma~\ref{lem:incidence} gives $D\ll t^2/N$, and
Lemma~\ref{lem:prefix}, whose hypothesis is
Theorem~\ref{thm:angular}, gives
\[
 N\ll t\sqrt D\ll\frac{t^2}{\sqrt N}.
\]
Hence $t\gg N^{3/4}\gg N_0^{3/4}$.
\qed

\medskip
The proof combines three inputs: the incidence bound $t\gg\sqrt{ND}$
for the number of directions, the coset count of
Lemma~\ref{lem:rank-cost}, which converts a small palette of dot
products into a small multiplicative rank, and the angular rank
theorem. Only the last one is arithmetic, and the exponent $3/4$ is
exactly its exponent $2$.

\begin{remark}[Beyond $3/4$]\label{rem:beyond}
The exponent $3/4$ is not a barrier:
$|\DotSet(P)|\gg|P|^{3/4+\varepsilon}$ holds with an absolute,
extremely small $\varepsilon>0$, without any improvement of
Theorem~\ref{thm:angular}. The idea indicated here appears in a
separate note \cite{LuNote}. Suppose that $t\le N^{3/4+\varepsilon}$.
A weighted form of the incidence bound of Lemma~\ref{lem:incidence},
applied to the lines $b\cdot x=\tau/a$ with $\tau\in\DotSet(P)$,
shows together with the prefix bound of Lemma~\ref{lem:prefix} that
the sets of radii on the rays have, on average, a large multiplicative
energy with the set $\DotSet(P)$ itself: its normalized value is
$\gg N^3/t^4$. The Balog--Szemer\'edi--Gowers theorem and the weak
polynomial Freiman--Ruzsa theorem \cite{GGMT} then give a large subset
of $P$, with equally many points on each of its rays, whose radii lie
in one multiplicative group of rank at most a small multiple of
$\log N$. After a rescaling we have about $N^{1/2}$ directions on
about $N^{1/4}$ concentric circles, and their dot products meet about
$N^{1/4}$ cosets of a group of such rank. The cosines $x,y,z$ of the
angles between three directions satisfy $x^2+y^2+z^2-2xyz=1$, and by
the theorem of Evertse, Schlickewei, and Schmidt \cite{ESS} a set
which meets $B$ cosets of a group of rank $r$ contains at most
$e^{O_k(r+1)}B^{2+1/k}$ solutions of this equation, for every
$k\ge2$. This forces additive structure in the angles on each circle,
and a last application of \cite{ESS} shows that circles whose squared
radii lie in different cosets share few cosets, so that about
$N^{1/2}$ cosets would be needed.
\end{remark}

\section{Rational directions and integer points}\label{sec:integer}

In the proof of Proposition~\ref{prop:abstract} the quadratic and the
joint budget serve only to bound the quantity $\cJ$. For the directions
of integer vectors $\cJ$ can be bounded directly, and one factor $\rho$
disappears. We first record what that proof gives without these two
budgets.

\begin{proposition}[One budget]\label{prop:onebudget}
Let $(W_\ell)_{\ell\in\cL}$ be a finite family of real symmetric
$n\times n$ matrices with zero diagonal, $n\ge2$, with weights
$\mu_\ell>0$. For each $\ell$ let $Q_\ell\succeq0$ and $\delta_\ell\ge0$
satisfy \eqref{eq:cert-trace}, with the same constants $0\le\theta<1$
and $C_1\ge1$. Put $Q=\sum_\ell\mu_\ell Q_\ell$ and
$F=-\sum_\ell\mu_\ell W_\ell$, and suppose that $Q_{ij}\le-g$ and
$F_{ij}\ge0$ for $i\ne j$, where $g>0$, and that
$\dim_\R\operatorname{span}\{W_\ell:\ell\in\cL\}\le\rho$. Then
\[
 (1-\theta)\,g\,n(n-1)
 \le2C_1\,\rho\sum_\ell\mu_\ell\,\mm_-(W_\ell)
 +C_1\,n\sum_\ell\mu_\ell\delta_\ell .
\]
\end{proposition}
\begin{proof}
We use the notation of the proof of Proposition~\ref{prop:abstract}.
The inequalities $G\le T$ and $\one^TQ\one\le T$ of \eqref{eq:TG} use
only $Q\succeq0$ and $Q_{ij}\le-g$, and the matching budget
\eqref{eq:match} uses only $F_{ij}\ge0$ and Lemma~\ref{lem:maximal}.
Summing \eqref{eq:cert-trace} with the weights $\mu_\ell$ therefore
gives
\[
 (1-\theta)\,T\le C_1\sum_\ell\mu_\ell\,\mm(W_\ell)+C_1n\delta_*
 \le\frac{2C_1\rho}n\,\cJ+C_1n\delta_* ,
\]
and $T\ge G\ge gn(n-1)$.
\end{proof}

\begin{proof}[Proof of Theorem~\ref{thm:height}]
Write $N_i=|v_i|^2$ and $u_i=v_i/\sqrt{N_i}$. The $u_i$ are unit
vectors in the band, so we are in the situation of
Section~\ref{sec:proof12}. The field $L\subset\R$ generated by their
coordinates is contained in $\Q(\sqrt{N_1},\ldots,\sqrt{N_n})$; let $d$
be its degree. As in Remark~\ref{rem:rational}, $L$ is totally real and
every embedding of $L$ maps each $u_i$ to $\pm u_i$, hence $c_{ij}$ to
$\pm c_{ij}$ and $\Delta_{ij}$ to $\pm\Delta_{ij}$, and we take for
$\cL$ the finite primes only, with the certificates $(Q_{\fp},0)$ of
Theorem~\ref{thm:finite}, whose constants are $(\frac12,\frac52,6)$.
The product formula \eqref{eq:product}, applied to $c_{ij}$ and to
$c_{ij}/\Delta_{ij}$ as in Section~\ref{sec:proof12}, gives for
$i\ne j$
\[
 \sum_{\fp}\mu_{\fp}W_{\fp}(i,j)=-dF_{ij}\le0,\qquad
 \sum_{\fp}\mu_{\fp}Q_{\fp}(i,j)\le-dg,
\]
and the span of the $W_{\fp}$ has dimension at most $\rho$.
Proposition~\ref{prop:onebudget}, with $dg$ in place of $g$ and all
$\delta_\ell=0$, gives
\begin{equation}\label{eq:one-height}
 \frac{dg}2\,n(n-1)\le5\rho\sum_{\fp}\mu_{\fp}\,\mm_-(W_{\fp}) .
\end{equation}
Now $c_{ij}=(v_i\cdot v_j)/\sqrt{N_iN_j}$, and $v_i\cdot v_j$ is a
nonzero integer. Hence, for $i\ne j$,
\[
 W_{\fp}(i,j)=\ord_{\fp}(v_i\cdot v_j)-\tfrac12\ord_{\fp}(N_i)
 -\tfrac12\ord_{\fp}(N_j)
 \ge-\tfrac12\bigl(\ord_{\fp}(N_i)+\ord_{\fp}(N_j)\bigr).
\]
A matching contains every index at most once, so
$\mm_-(W_{\fp})\le\frac12\sum_i\ord_{\fp}(N_i)$, and by
\eqref{eq:product} for the positive integer $N_i$,
\[
 \sum_{\fp}\mu_{\fp}\,\mm_-(W_{\fp})
 \le\frac12\sum_i\sum_{\fp}\log N\fp\,\ord_{\fp}(N_i)
 =\frac d2\sum_i\log N_i .
\]
With \eqref{eq:one-height} this is the theorem, since
$g=\frac12\log3$.
\end{proof}

The reduction of Section~\ref{sec:reduction} treats rays of different
occupancies one prefix at a time. With a bound that is linear in the
rank this would cost a logarithm, which the following form of
Lemma~\ref{lem:rank-cost} avoids: the cosets are fixed once for all
prefixes.

\begin{lemma}[Weighted rank cost]\label{lem:weighted}
In the setting of Section~\ref{sec:reduction}, order the rays so that
$h_1\ge\cdots\ge h_D$, put $h_{D+1}=0$, and let $\rho_j$ be the
multiplicative rank of the cosines $u_i\cdot u_k$ with $i,k\le j$; thus
$\rho_1=0$. Then
\[
 h_1+\frac12\sum_{j=1}^D(h_j-h_{j+1})\,\rho_j\le t .
\]
\end{lemma}
\begin{proof}
Dividing all $g_{ik}$ and $\DotSet(P)$ by $g_{11}$, we may assume
$g_{11}=1$; recall that $1\in A_i$ for all $i$. We follow the proof of
Lemma~\ref{lem:rank-cost}. Let $H=A_1$, $\Gamma=\langle H\rangle$,
$r=\rank\Gamma$, and $V=\bigcup_ig_{1i}A_i$, and suppose that $V$ meets
$m_1$ cosets of $\Gamma$. As there, $HV\subset\DotSet(P)$ has at least
$(1+r/2)h_1+(m_1-1)h_1$ elements, and the group $\Gamma_1$ generated by
$\Gamma$ and one element of $V$ from each of the other $m_1-1$ cosets
contains $HV$ and all the $A_i$, and has rank at most $r+m_1-1$.

For a coset $C\ne\Gamma_1$ of $\Gamma_1$ that contains some $g_{ik}$,
let $k(C)$ be the least $j$ such that $C$ contains some $g_{ab}$ with
$a,b\le j$, and fix such a pair $(a,b)$. The set
$g_{ab}A_a\subset g_{ab}A_aA_b\subset\DotSet(P)$ lies in $C$ and has
$h_a\ge h_{k(C)}$ elements. These sets are disjoint from each other and
from $HV\subset\Gamma_1$. Hence
\begin{equation}\label{eq:weighted-count}
 t\ge h_1\Bigl(\frac r2+m_1\Bigr)+\sum_Ch_{k(C)} .
\end{equation}
On the other hand, the numbers $g_{ab}$ with $a,b\le j$ lie in the
group generated by $\Gamma_1$ and one element of each $C$ with
$k(C)\le j$, so, as at the end of the proof of
Lemma~\ref{lem:rank-cost},
$\rho_j\le r+m_1-1+\#\{C:k(C)\le j\}$. We multiply by
$h_j-h_{j+1}\ge0$ and sum over $j$. Since
$\sum_{j\ge k}(h_j-h_{j+1})=h_k$,
\[
 \sum_{j=1}^D(h_j-h_{j+1})\,\rho_j
 \le h_1(r+m_1-1)+\sum_Ch_{k(C)}\le2(t-h_1)
\]
by \eqref{eq:weighted-count}.
\end{proof}

When all rays carry the same number $h$ of points, the lemma says that
$h+\frac12h\rho_D\le t$, which is Lemma~\ref{lem:rank-cost}.

\begin{proof}[Proof of Theorem~\ref{thm:integer}]
As in Sections~\ref{sec:reduction} and \ref{sec:main} we may assume
that $0\notin P$ and that $P$ lies in a sector of angle $\pi/6$, at
the cost of replacing $N$ by a number that is at least $N/24$; the
hypothesis on the points is preserved. We use the notation of
Lemma~\ref{lem:weighted}. Every ray is spanned by an integer vector
$v$ with $|v|^2\le2X^2$, so for $j\ge2$ Theorem~\ref{thm:height},
applied to the first $j$ rays, gives
\[
 \frac{\log3}2\,(j-1)\le5\rho_j\log(2X^2),
\]
and this also holds for $j=1$. We multiply by $h_j-h_{j+1}\ge0$ and
sum over $j$. Since
$\sum_j(j-1)(h_j-h_{j+1})=\sum_{j\ge2}h_j=N-h_1$,
Lemma~\ref{lem:weighted} gives
\[
 \frac{\log3}2\,(N-h_1)
 \le5\log(2X^2)\sum_{j=1}^D(h_j-h_{j+1})\,\rho_j
 \le10\log(2X^2)\,(t-h_1) .
\]
As $10\log(2X^2)\ge\frac12\log3$, it follows that
$N\ll t\log(2X^2)\le2t\log(2X)$.
\end{proof}

\begin{remark}\label{rem:integer-scope}
A point with rational coordinates is a positive multiple of an integer
vector; if the numerators and denominators of its coordinates are at
most $X$, the coordinates of this vector are at most $X^2$. So
Theorem~\ref{thm:integer} applies to point sets with rational
coordinates of bounded height. Both theorems of this section are sharp
up to constants and the logarithm for the grid $\{1,\ldots,m\}^2$: its
directions in the sector considered in the introduction satisfy
$D\asymp\rho\log\rho$ with $|v_i|^2\le2m^2$, and its dot products are
positive integers at most $2m^2$. We do not know whether the logarithm
in Theorem~\ref{thm:integer} is necessary.
\end{remark}

\begin{remark}[Heights]\label{rem:heights}
The proof of Theorem~\ref{thm:height} uses the integrality of the
vectors only to bound $\sum_{\fp}\mu_{\fp}\mm_-(W_{\fp})$ by the
heights $\sum_i\log N_i$. For real directions, after the
specialization of Section~\ref{sec:proof12}, we have no such bound,
and in Proposition~\ref{prop:abstract} the quadratic and the joint
budget bound $\cJ$ instead, at the cost of the second factor $\rho$.
So the exponent $2$ of Theorem~\ref{thm:angular} is the price of not
controlling the heights. We do not know whether it can be lowered; the
improvement of the exponent $3/4$ in Remark~\ref{rem:beyond} is
obtained by other means.
\end{remark}

\section{Equally spaced directions}\label{sec:equal}

We prove Theorem~\ref{thm:equal}. Throughout this section $D\ge2$ and
$0<D\alpha\le\pi/6$; we write $c_k=\cos(k\alpha)$ for $1\le k<D$, so
that $c_k>0$, and $\rho$ for the multiplicative rank of
$c_1,\ldots,c_{D-1}$. Let $z=e^{2\mathrm i\alpha}$. Then
\begin{equation}\label{eq:cos-z}
 c_k^2=\frac{(1+z^k)^2}{4z^k}\qquad(1\le k<D),
\end{equation}
and in particular $z^k\ne-1$ for these $k$.

Suppose first that $\cos\alpha$ is transcendental. Then $\rho=D-1$.
Indeed, $c_k=T_k(\cos\alpha)$ for the Chebyshev polynomial $T_k$, so a
relation $\prod_kc_k^{n_k}=1$ with integers $n_k$, not all zero, would
give the polynomial identity
$\prod_{n_k>0}T_k^{n_k}=\prod_{n_k<0}T_k^{-n_k}$. Let $k_0$ be the
largest $k$ with $n_k\ne0$. At $x=\cos(\pi/(2k_0))$ we have
$T_{k_0}(x)=0$ and $T_k(x)=\cos(k\pi/(2k_0))\ne0$ for $1\le k<k_0$, so
exactly one side vanishes, a contradiction.

From now on $\cos\alpha$ is algebraic. Then $z$ is algebraic, and we
use the following notation. Let $K=\Q(z)$ and $d=[K:\Q]$. The letter
$\sigma$ runs over the $d$ embeddings $K\to\C$, and $z_\sigma=\sigma(z)$
are the conjugates of $z$, which are distinct. The letter $v$ runs over
the finite places of $K$, with the normalized absolute values
$|\cdot|_v$, so that the product formula reads
\begin{equation}\label{eq:pf-emb}
 \sum_\sigma\log|\sigma(x)|+\sum_v\log|x|_v=0\qquad(x\in K^\times).
\end{equation}
With $\log^+t=\max(\log t,0)$ we put
\[
 \Lambda=\sum_\sigma\log^+|z_\sigma|+\sum_v\log^+|z|_v ,
\]
which is $d$ times the logarithmic Weil height of $z$. We call a
function $\ell\colon K^\times\to\R$ \emph{logarithmic} if
$\ell(xy)=\ell(x)+\ell(y)$; the functions $\log|\sigma(\cdot)|$ and
$\log|\cdot|_v$ are logarithmic.

\begin{lemma}[From the cosines to $K$]\label{lem:transfer}
Let $\ell_r$, $r\in R$, be finitely many logarithmic functions, let
$\mathcal P\subset\{1,\ldots,D-1\}$, and let $a,b\in\R^R$. Then the
matrix with entries $\ell_r(1+z^p)+a_r+p\,b_r$, where $r\in R$ and
$p\in\mathcal P$, has rank at most $\rho+2$.
\end{lemma}
\begin{proof}
By \eqref{eq:cos-z},
$\ell_r(1+z^p)=\frac12\ell_r(c_p^2)+\frac12\ell_r(4)+\frac p2\ell_r(z)$.
So the matrix differs from $\frac12G$, where $G_{rp}=\ell_r(c_p^2)$, by
a matrix of rank at most two, and it suffices to show that
$\rank G\le\rho$. Choose columns $p_1,\ldots,p_t$ of $G$ that form a
basis of its column space. If $\sum_sn_s\log c_{p_s}=0$ with integers
$n_s$, then $\prod_s(c_{p_s}^2)^{n_s}=1$ in $K$, hence
$\sum_sn_sG_{rp_s}=0$ for every $r$, and all $n_s$ vanish. Thus
$\log c_{p_1},\ldots,\log c_{p_t}$ are linearly independent over $\Q$,
and $t\le\rho$.
\end{proof}

For an element $w$ of a field and an integer $p\ge1$ we write
\[
 a_p(w)=\sum_{j=0}^{p-1}(-w)^j,
 \qquad\text{so that}\qquad(1+w)\,a_p(w)=1+w^p\quad\text{for odd }p .
\]
For an odd prime $p$ this is the value at $w$ of the cyclotomic
polynomial $\Phi_{2p}$. We put $A_p=a_p(z)\in K^\times$ for odd $p<D$.
In both cases below the columns of our matrices are indexed by the
primes of a dyadic interval; we write $P_m$ for the number of primes
$p$ with $m/2<p<m$. By the argument of Erd\H{o}s for Bertrand's
postulate \cite{Erdos},
\begin{equation}\label{eq:dyadic}
 P_m\gg m/\log m\qquad(m\ge m_0).
\end{equation}

\subsection{Large height}

\begin{lemma}\label{lem:near}
Let $w\in\C$ with $|w|\le1$, and let $M\ge2$ be an integer.
\begin{enumerate}
\item[\textup{(i)}] If $p,q<M$ are coprime odd positive integers with
$|1+w^p|<\varepsilon$ and $|1+w^q|<\varepsilon$, then
$|1+w|<2M\varepsilon$.
\item[\textup{(ii)}] We have $|a_p(w)|\le p$ for all $p$, and
$|a_p(w)|\ge1/(8M^3)$ for all odd primes $p<M$ with at most one
exception.
\end{enumerate}
\end{lemma}
\begin{proof}
(i) Choose integers $1\le a\le q$ and $0\le b\le p$ with $ap=bq+1$.
As $p$ and $q$ are odd, $a$ and $b$ have different parity. For complex
numbers $x,y$ of absolute value at most one we have
$|x^n-y^n|\le n|x-y|$. Since $w\,(w^q)^b=(w^p)^a$ and
$(-1)^a=-(-1)^b$,
\[
 |1+w|=\bigl|w(-1)^b-(-1)^a\bigr|
 \le\bigl|(w^q)^b-(-1)^b\bigr|+\bigl|(w^p)^a-(-1)^a\bigr|
 <(a+b)\varepsilon\le2M\varepsilon .
\]
(ii) The upper bound is clear. If $|1+w|<1/(2M^2)$, then
$|(-w)^j-1|\le j|1+w|$ gives $|a_p(w)-p|\le p^2|1+w|/2<1/4$ for
$p<M$, and there is no exception. Otherwise
$|a_p(w)|=|1+w^p|/|1+w|\ge|1+w^p|/2$ for odd $p$, and by (i) with
$\varepsilon=1/(4M^3)$ at most one odd prime $p<M$ has
$|1+w^p|<1/(4M^3)$.
\end{proof}

\begin{lemma}\label{lem:finite-private}
Let $v$ be a finite place of $K$, and let $p\ne q$ be odd primes. If
$|z|_v\ne1$, then $|a_p(z)|_v=\max(1,|z|_v)^{p-1}$. If $|z|_v=1$, then
$|a_p(z)|_v\le1$, and $|a_p(z)|_v<1$ and $|a_q(z)|_v<1$ do not both
hold.
\end{lemma}
\begin{proof}
If $|z|_v<1$ the term $1$ of $a_p(z)$ dominates, and if $|z|_v>1$ the
term $z^{p-1}$ does. Let $|z|_v=1$; then $|a_p(z)|_v\le1$. Call
$x\in K$ \emph{principal} if $|x-1|_v<1$; the principal elements form
a group under multiplication. Suppose that $|a_p(z)|_v<1$ and
$|a_q(z)|_v<1$. Since $|1+z|_v\le1$, we get $|1+z^p|_v<1$, that is,
$(-z)^p$ is principal, and so is $(-z)^q$. With $ap=bq+1$ as in the
proof of Lemma~\ref{lem:near}, the identity
$(-z)\bigl((-z)^q\bigr)^b=\bigl((-z)^p\bigr)^a$ shows that $-z$ is
principal. Then every $(-z)^j$ is principal, so $|a_p(z)-p|_v<1$ and
therefore $|p|_v<1$; likewise $|q|_v<1$. This contradicts $ap-bq=1$,
because integers have absolute value at most one.
\end{proof}

\begin{lemma}[Private entries]\label{lem:pivot}
Let $H$ be a real matrix whose columns are indexed by a finite set
$\mathcal P$ and whose rows are of two kinds. In a row of the first
kind all entries are at most $E$, and at most one of them is less than
$-E$; there are $d$ such rows. In a row of the second kind all entries
are nonpositive, and at most one of them is nonzero. Suppose that
$E>0$ and that every column sum is at most $-M$, where $M>0$ and
$M\ge5dE$. Then $\rank H\ge|\mathcal P|/2$.
\end{lemma}
\begin{proof}
Let $\mathcal P_1$ be the set of columns that have a nonzero entry in
some row of the second kind; choose such a row $f(p)$ for each
$p\in\mathcal P_1$. Let $J=\mathcal P\setminus\mathcal P_1$. If
$J=\varnothing$ we put $J'=\varnothing$ and pass to the next paragraph.
Otherwise, for $p\in J$ the rows of the first kind have sum at most
$-M<0$ in column $p$; in particular $d\ge1$. Let $X_p$ be the set of
rows of the first kind whose entry in column $p$ is less than $-E$.
The other entries of the column are at least $-E$, so the entries in
$X_p$ have sum at most $-M+dE\le-4dE$, and $X_p\ne\varnothing$. The
sets $X_p$, $p\in J$, are disjoint, so $\sum_{p\in J}|X_p|\le d$, and
the set $J'$ of those $p\in J$ with $|X_p|\le2d/|J|$ has at least
$|J|/2$ elements. For
$p\in J'$ some row $r(p)\in X_p$ has an entry at most
$-4dE/|X_p|\le-2|J|E$ in column $p$, while its entries in the other
columns of $J'$ have absolute value at most $E$. The rows $r(p)$ are
distinct.

We claim that the columns in $\mathcal P_1\cup J'$ are linearly
independent. In a linear relation between them, the row $f(p)$ shows
that the coefficient of the column $p\in\mathcal P_1$ vanishes. The
remaining relation, restricted to the rows $r(p)$, $p\in J'$, has a
strictly diagonally dominant matrix, since
$(|J'|-1)E<2|J|E$. So all coefficients vanish, and
$\rank H\ge|\mathcal P_1|+|J|/2\ge|\mathcal P|/2$.
\end{proof}

\begin{proposition}[Large height]\label{prop:large}
If $D\ge4$ and $\Lambda>61\,d\log(2D)/D$, then $\rho+2\ge P_D/2$.
\end{proposition}
\begin{proof}
Let $\mathcal P$ be the set of primes $p$ with $D/2<p<D$; they are
odd. For $p\in\mathcal P$ we put
\[
 H_{\sigma p}=\log|\sigma(A_p)|-(p-1)\log^+|z_\sigma|,
 \qquad
 H_{vp}=\log|A_p|_v-(p-1)\log^+|z|_v ,
\]
where $\sigma$ runs over the embeddings and $v$ over a finite set of
finite places outside of which all these numbers vanish. Since
$A_p=(1+z^p)/(1+z)$, Lemma~\ref{lem:transfer} shows that
$\rank H\le\rho+2$. By the product formula \eqref{eq:pf-emb} for
$A_p$, the sum of the column $p$ is $-(p-1)\Lambda\le-M$ with
$M=D\Lambda/4$.

By Lemma~\ref{lem:finite-private} the rows $v$ are of the second kind
in Lemma~\ref{lem:pivot}. For an embedding $\sigma$ let $w=z_\sigma$ if
$|z_\sigma|\le1$ and $w=1/\bar z_\sigma$ otherwise. Then $|w|\le1$ and
$H_{\sigma p}=\log|a_p(w)|$. By Lemma~\ref{lem:near} with $M=D$, the
rows $\sigma$ are of the first kind with $E=\log(8D^3)=3\log(2D)$, and
there are $d$ of them. Finally
$M>\frac{61}4\,d\log(2D)>5dE$, and Lemma~\ref{lem:pivot} gives
$\rank H\ge|\mathcal P|/2$.
\end{proof}

\subsection{Denominators and separated conjugates}

\begin{lemma}[Denominators]\label{lem:denominator}
The number $n=\prod_v\max(1,|z|_v)$ is a positive integer, $nz$ is an
algebraic integer, and $z$ is a root of a polynomial $h\in\Z[X]$ of
degree $d$ with leading coefficient $\pm n$. Consequently,
\begin{equation}\label{eq:disc}
 \sum_{\sigma\ne\tau}\log|z_\sigma-z_\tau|\ge-(2d-1)\log n .
\end{equation}
\end{lemma}
\begin{proof}
Let $\cO$ be the ring of integers of $K$. The fractional ideal
$J_0=\cO+z\cO$ contains $\cO$, and its inverse
$\mathfrak b=J_0^{-1}=\{x\in\cO:xz\in\cO\}$ is the denominator ideal
of $z$. At a finite place $v$ the ideal $J_0$ is generated by an
element of absolute value $\max(1,|z|_v)$, so $n$ is the norm of
$\mathfrak b$. The group $\cO/\mathfrak b$ has order $n$, so
$n\in\mathfrak b$ and $nz\in\cO$. The ideal $I=nJ_0=n\cO+nz\cO$ of
$\cO$ has norm $n^d/n=n^{d-1}$; it contains $n\cO$ with index $n$, and
multiplication by $z$ maps $n\cO$ into $I$. Choose $\Z$-bases of
$n\cO$ and of $I$, and let $B$ and $Z$ be the integer matrices, in
these bases, of the inclusion $n\cO\subset I$ and of the map
$x\mapsto zx$ from $n\cO$ to $I$. Then $|\det B|=n$ and $Z=TB$, where
$T$ is the rational matrix of the multiplication by $z$ on $K$ in the
basis of $I$, which is a basis of $K$ over $\Q$. Hence
\[
 h(X)=\det(XB-Z)=\det(X-T)\det B
\]
is an integer polynomial of degree $d$ with leading coefficient
$\pm n$, and $h(z)=0$ by the Cayley--Hamilton theorem.

The $d$ distinct numbers $z_\sigma$ are roots of $h$, so
$h=\pm n\prod_\sigma(X-z_\sigma)$ and
$h'(z_\sigma)=\pm n\prod_{\tau\ne\sigma}(z_\sigma-z_\tau)$. Since
$h'$ has integer coefficients and degree $d-1$,
$|h'(z)|_v\le\max(1,|z|_v)^{d-1}$ for every $v$. The product formula
\eqref{eq:pf-emb} for $h'(z)$ gives
$\sum_\sigma\log|h'(z_\sigma)|\ge-(d-1)\log n$, which is
\eqref{eq:disc}.
\end{proof}

We now reflect the conjugates into the closed unit disk: let
$w_\sigma=z_\sigma$ if $|z_\sigma|\le1$ and $w_\sigma=1/\bar z_\sigma$
otherwise. Then $0<|w_\sigma|\le1$, and
$|1+w_\sigma^p|=|1+z_\sigma^p|\,\max(1,|z_\sigma|)^{-p}$. By the
product formula for $z$,
\begin{equation}\label{eq:radial}
 \sum_\sigma\log\frac1{|w_\sigma|}=\sum_\sigma\bigl|\log|z_\sigma|\bigr|
 =2\sum_\sigma\log^+|z_\sigma|+\sum_v\log|z|_v\le2\Lambda .
\end{equation}
The identity
$|1-x\bar y|^2-|x-y|^2=(1-|x|^2)(1-|y|^2)$ shows that
$|1-w_\sigma\bar w_\tau|\ge
|z_\sigma-z_\tau|/(\max(1,|z_\sigma|)\max(1,|z_\tau|))$, with equality
if exactly one of the two conjugates lies outside the unit disk. With
\eqref{eq:disc} and $\log n=\sum_v\log^+|z|_v$ we get
\begin{equation}\label{eq:interaction}
 \sum_{\sigma\ne\tau}\log|1-w_\sigma\bar w_\tau|
 \ge-(2d-1)\log n-2(d-1)\sum_\sigma\log^+|z_\sigma|\ge-2d\Lambda .
\end{equation}

\begin{lemma}[Separated conjugates]\label{lem:separated}
Let $m\ge2$ be an integer with $m\Lambda\le d/4000$ and
$m\log(2m)\le d$. Then there is a set $I$ of at least $m/220$
embeddings such that $|w_\sigma|\ge e^{-1/(1000m)}$ for $\sigma\in I$
and such that the points $u_\sigma=w_\sigma/|w_\sigma|$,
$\sigma\in I$, have pairwise distances greater than $1/(2m)$.
\end{lemma}
\begin{proof}
Let $a_k=|\sum_\sigma w_\sigma^k|^2
=\sum_{\sigma,\tau}\Re\,(w_\sigma\bar w_\tau)^k$, and let
$s=e^{-1/(2m)}$ and $t=s^2$. The series
$-\log|1-x|=\Re\sum_{k\ge1}x^k/k$, applied to
$x=sw_\sigma\bar w_\tau$, gives
\[
 Q:=\sum_{k\ge1}\frac{s^k}k\,a_k
 =-\sum_{\sigma,\tau}\log|1-sw_\sigma\bar w_\tau| .
\]
For $|x|\le1$ we have $|1-sx|^2-s|1-x|^2=(1-s)(1-s|x|^2)\ge0$, so
$-\log|1-sx|\le-\log|1-x|+1/(4m)$ if $x\ne1$. We use this for
$x=w_\sigma\bar w_\tau$ with $\sigma\ne\tau$; here $x\ne1$ because the
conjugates are distinct. For $\sigma=\tau$ we use
$|1-s|w_\sigma|^2|\ge1-s\ge1/(4m)$. By
\eqref{eq:interaction},
\[
 Q\le2d\Lambda+\frac{d^2}{4m}+2d\log(2m) .
\]
The Poisson kernel $\Pi(x)=\Re\frac{1+tx}{1-tx}
=\frac{1-t^2|x|^2}{|1-tx|^2}$ is nonnegative on the closed unit disk
and equals $1+2\sum_{k\ge1}t^k\Re x^k$. Since
$t^k=s^k\cdot s^k\le2m\,s^k/k$, the assumptions on $m$ give
\[
 \sum_{\sigma,\tau}\Pi(w_\sigma\bar w_\tau)=d^2+2\sum_{k\ge1}t^ka_k
 \le d^2+4mQ\le11d^2 .
\]
Let $G$ be the set of embeddings with
$|w_\sigma|\ge e^{-1/(1000m)}$. By \eqref{eq:radial} its complement
has at most $2000m\Lambda\le d/2$ elements, so $|G|\ge d/2$. If
$\sigma,\tau\in G$ and $|u_\sigma-u_\tau|\le1/m$, then
$1-t^2|w_\sigma\bar w_\tau|^2\ge1-t^2\ge1/m$ and
$|1-tw_\sigma\bar w_\tau|\le(1-e^{-1.002/m})+|u_\sigma-u_\tau|
\le2.002/m$, so $\Pi(w_\sigma\bar w_\tau)\ge m/5$. As $\Pi\ge0$, the
number of such ordered pairs, including $\sigma=\tau$, is at most
$55d^2/m$.

Let $I\subset G$ be a maximal subset whose points $u_\sigma$ have
pairwise distances greater than $1/(2m)$. Every $\sigma\in G$ has a
point of $I$ within distance $1/(2m)$; assigning one such point to
each $\sigma$, we partition $G$ into $|I|$ classes, and two elements
of the same class are within distance $1/m$. By the Cauchy--Schwarz
inequality, $(d/2)^2\le|G|^2\le|I|\cdot55d^2/m$, and $|I|\ge m/220$.
\end{proof}

\subsection{Separated samples detect rank}

\begin{lemma}[Large sieve]\label{lem:sieve}
Let $u_1,\ldots,u_S$ be complex numbers of absolute value one with
$|u_i-u_j|\ge\delta>0$ for $i\ne j$, let $N\ge1$ be an integer, and
let $b_j\in\C$ for $0\le j\le N$. Then
\[
 \sum_{i=1}^S\Bigl|\sum_{j=0}^Nb_ju_i^j\Bigr|^2
 \le32\Bigl(N+\frac1{N\delta^2}+\frac SN\Bigr)\sum_{j=0}^N|b_j|^2 .
\]
\end{lemma}
\begin{proof}
By duality it suffices to prove that
$\sum_{j=0}^N|\sum_ia_i\bar u_i^{\,j}|^2$ is at most the same multiple
of $\sum_i|a_i|^2$, for all $a_i\in\C$. For $0\le j\le N$ there are at
least $N$ pairs $(b,b')$ of integers in $[0,2N)$ with $b'-b=j$, and
$|\sum_ia_iu_i^b\bar u_i^{\,b'}|=|\sum_ia_i\bar u_i^{\,j}|$ for such a
pair. Hence the sum in question is at most
\[
 \frac1N\sum_{b,b'<2N}\Bigl|\sum_ia_iu_i^b\bar u_i^{\,b'}\Bigr|^2
 =\frac1N\sum_{i,i'}a_i\bar a_{i'}\,|g(u_i\bar u_{i'})|^2
 \le\frac1N\sum_i|a_i|^2\sum_{i'}|g(u_i\bar u_{i'})|^2,
\]
where $g(x)=\sum_{b<2N}x^b$. Here $|g(1)|^2=4N^2$, and
$|g(u_i\bar u_{i'})|\le2/|u_i-u_{i'}|$ for $i'\ne i$. It remains to
show that $\sum_{i'\ne i}|u_i-u_{i'}|^{-2}\le8/\delta^2+2S$. We may
assume $u_i=1$. The points $u_{i'}$ with real part at most $2^{-1/2}$
contribute at most $2$ each. For two points $x+\mathrm iy$ and
$x'+\mathrm iy'$ of the unit circle with real parts greater than
$2^{-1/2}$ we have $|x-x'|\le|y-y'|$, so their distance is at most
$\sqrt2\,|y-y'|$. Hence the imaginary parts of these points and of the
point $1$ are $\delta/\sqrt2$-separated, the $k$-th smallest positive
one is at least $k\delta/\sqrt2$, and
$\sum_{k\ge1}2/(k\delta)^2\le4/\delta^2$; the same holds for the
negative ones.
\end{proof}

\begin{lemma}[Rank from a correlation]\label{lem:trace}
Let $L$ and $W$ be real matrices of the same shape, and suppose that
$|Wb|^2\le B|b|^2$ for all vectors $b$. Then
\[
 \Bigl(\sum_{i,p}L_{ip}W_{ip}\Bigr)^2
 \le\rank(L)\cdot B\cdot\sum_{i,p}L_{ip}^2 .
\]
\end{lemma}
\begin{proof}
Let $e_1,\ldots,e_r$ be an orthonormal basis of the row space of $L$,
so that $r=\rank L$, and write $L_i$, $W_i$ for the rows. Then
$\sum_iL_i\cdot W_i=\sum_{i,k}(L_i\cdot e_k)(W_i\cdot e_k)$, and by the
Cauchy--Schwarz inequality its square is at most
$\sum_{i,k}(L_i\cdot e_k)^2\cdot\sum_k|We_k|^2\le\sum_i|L_i|^2\cdot rB$.
\end{proof}

\begin{proposition}[Small height]\label{prop:small}
There are absolute constants $c>0$ and $m_0$ such that the following
holds. Let $m$ be an integer with $m_0\le m\le D$,
$m\Lambda\le d/4000$ and $m\log(2m)\le d$. Then $\rho+2\ge c\,P_m$.
\end{proposition}
\begin{proof}
Let $\mathcal P$ be the set of primes $p$ with $m/2<p<m$. By
Lemma~\ref{lem:transfer}, applied to the functions
$\log|\sigma(\cdot)|$ with $a_\sigma=-\frac12\log2$ and
$b_\sigma=-\log^+|z_\sigma|$, the matrix
\[
 L_{\sigma p}=\log|1+w_\sigma^p|-\tfrac12\log2
\]
has rank at most $\rho+2$. We bound from below the rank of a submatrix.
Let $I$ be the set of Lemma~\ref{lem:separated}; removing elements, we
may assume $m/220\le|I|\le m$. For $\sigma\in I$ and $p\le m$ we have
$w_\sigma^p=ru_\sigma^p$ with $r=|w_\sigma|^p\in[e^{-0.001},1]$.

\emph{Removing large entries.} At most one $\sigma\in I$ has
$|1+w_\sigma|<1/(2m^2)$: for two of them
$|w_\sigma-w_\tau|<1/m^2$, and
$|u_\sigma-w_\sigma|=1-|w_\sigma|\le|1+w_\sigma|$, so that
$|u_\sigma-u_\tau|<2/m^2\le1/(2m)$. We remove it. For each remaining
$\sigma$, by Lemma~\ref{lem:near}(i)
at most one $p\in\mathcal P$ has $|1+w_\sigma^p|<1/(4m^3)$. We split
$\mathcal P$ into two halves; for one of them, which we call
$\mathcal P'$, at most half of the remaining rows have such an entry
in $\mathcal P'$, and we remove these rows as well. We are left with
sets $I'$ and $\mathcal P'$ of sizes $S\ge m/1200$ and $P'\ge P_m/3$
such that $|1+w_\sigma^p|\ge1/(4m^3)$, and therefore
$-\log(6m^3)\le L_{\sigma p}\le\frac12\log2$, on $I'\times\mathcal P'$.

\emph{The test matrix.} Let $W_{\sigma p}=\Re u_\sigma^p$ on
$I'\times\mathcal P'$. By Lemma~\ref{lem:sieve} with $\delta=1/(2m)$
and $N=m$ we have $|Wb|^2\le Cm|b|^2$ for all real vectors $b$.

\emph{The correlation.} With $x=W_{\sigma p}$ we have
$|1+w_\sigma^p|^2=1+r^2+2rx$, so
$L_{\sigma p}=\frac12\log\bigl(r(1+x)+\frac12(1-r)^2\bigr)$. If
$x\ge0$, then $L_{\sigma p}\ge\frac12\log r+\frac12\log(1+x)
\ge x/4-0.0005$. If $x<0$, then
$L_{\sigma p}\le\frac12\log(1+x+10^{-6})\le(x+10^{-6})/2$. In both
cases $xL_{\sigma p}\ge x^2/4-0.0005$. Moreover
$x^2=\frac12(1+\Re u_\sigma^{2p})$, and by Lemma~\ref{lem:sieve} with
$N=2m$ and the Cauchy--Schwarz inequality
$|\sum_{\sigma,p}u_\sigma^{2p}|\le\sqrt{S\cdot CmP'}\le SP'/8$ for
large $m$. Hence
\[
 \sum_{\sigma\in I',\,p\in\mathcal P'}L_{\sigma p}W_{\sigma p}
 \ge\frac{SP'}{10} .
\]

\emph{The mean square.} We claim that
$\sum_{\sigma,p}L_{\sigma p}^2\le CSP'$; here and below the sums are
over $I'\times\mathcal P'$. As
$|1+rx'|^2=(1-r)^2+r|1+x'|^2$ for $|x'|=1$, an entry
$L_{\sigma p}<-k$, with an integer $k\ge1$, requires
$|1+u_\sigma^p|<e^{-k+1/2}$. For an integer $H\ge1$ and $|x'|=1$ let
$F_H(x')=H^{-1}|\sum_{b<H}x'^b|^2
=1+2\sum_{j=1}^{H-1}(1-j/H)\Re x'^j$. Then $F_H\ge0$, and
$F_H(x')\ge H/4$ if $|1-x'|\le1/H$. Applying
Lemma~\ref{lem:sieve} to the frequencies $jp$, $p\in\mathcal P'$, with
$N=jm$, we get $|\sum_{\sigma,p}u_\sigma^{jp}|\le\sqrt{S\cdot CjmP'}$,
and therefore
\[
 \#\{(\sigma,p):|1+u_\sigma^p|\le1/H\}
 \le\frac4H\sum_{\sigma,p}F_H(-u_\sigma^p)
 \le CSP'\Bigl(\frac1H+\sqrt{\frac H{P'}}\Bigr).
\]
With $H$ the integer part of $\min(e^{k-1/2},P'^{1/3})$ this shows
that at most $CSP'(e^{-k}+P'^{-1/3})$ entries are less than $-k$.
Since $L_{\sigma p}^2\le1+\sum_{1\le k<|L_{\sigma p}|}(2k+1)$ and no
entry is less than $-\log(6m^3)$,
\[
 \sum_{\sigma,p}L_{\sigma p}^2
 \le SP'\Bigl(1+C\sum_{k\ge1}(2k+1)e^{-k}
 +C\,\frac{(\log(6m^3)+2)^2}{P'^{1/3}}\Bigr)\le CSP'
\]
for large $m$, by \eqref{eq:dyadic}.

\emph{Conclusion.} Let $L'$ be the restriction of $L$ to
$I'\times\mathcal P'$. Lemma~\ref{lem:trace}, applied to $L'$ and $W$,
gives $(SP'/10)^2\le\rank(L')\cdot Cm\cdot CSP'$, and
$\rank L'\le\rank L$. Hence $\rho+2\ge\rank L\gg SP'/m\gg P_m$.
\end{proof}

\subsection{Proof of Theorem~\ref{thm:equal}}

We use Dobrowolski's theorem \cite{Dob} in the following weak form:
there is an absolute constant $b>0$ such that a nonzero algebraic
integer of degree $d$ which is not a root of unity has logarithmic
Mahler measure at least $b/\log^3(2d)$. It follows that
\begin{equation}\label{eq:dob}
 \Lambda\ge\frac{b'}{\log^3(2d)},\qquad b'=\min(b,\log^42),
 \qquad\text{if $z$ is not a root of unity.}
\end{equation}
Indeed, if $z$ is an algebraic integer then $\Lambda$ is the
logarithmic Mahler measure of $z$, and otherwise
$\Lambda\ge\log n\ge\log2$ in the notation of
Lemma~\ref{lem:denominator}.

\begin{proof}[Proof of Theorem~\ref{thm:equal}]
Since $0<\cos\alpha<1$ we have $\rho\ge1$, so that $\rho+2\le3\rho$,
and we may assume that $D$ is large. The case of a transcendental
$\cos\alpha$ was treated at the beginning of this section, so let
$\cos\alpha$ be algebraic. If $\Lambda>61\,d\log(2D)/D$, then
Proposition~\ref{prop:large} and \eqref{eq:dyadic} give
$3\rho\ge\rho+2\gg D/\log D$.

Let $\Lambda\le61\,d\log(2D)/D$, and let
$m=\lfloor\kappa D/\log^5(2D)\rfloor$ with
$\kappa=\min(1,b'/61,1/244000)$. Then $m\le D$ and
$m\Lambda\le61\kappa d\le d/4000$. We claim that
$d\ge\kappa D/\log^4(2D)$, so that $m\log(2m)\le m\log(2D)\le d$. This is
clear if $d\ge D$. If $z$ is not a root of unity and $d<D$, it follows
from \eqref{eq:dob}:
$b'/\log^3(2D)\le\Lambda\le61\,d\log(2D)/D$. If $z$ is a root of unity
of order $N$, then $\alpha N\in\pi\Z$, so $N\ge6D$, and
$d=\varphi(N)\ge N/(1+\log_2N)$, because the $i$-th prime divisor of
$N$ is at least $i+1$ and $N$ has at most $\log_2N$ prime divisors.
As $x/(1+\log_2x)$ increases for $x\ge2$, we get
$d\ge6D/(1+\log_2(6D))\ge D/\log^4(2D)$.
Proposition~\ref{prop:small} and \eqref{eq:dyadic} now give
$3\rho\ge\rho+2\gg m/\log m\gg D/\log^6(2D)$.

For the dot products, let $u_0,\ldots,u_{D-1}$ be the unit vectors of
the $D$ directions, and let $P$ contain the points $au_i$ with
$a\in A_i$, where $A_i\subset\R_{>0}$ has $h$ elements. The numbers
$g_{ij}=u_i\cdot u_j=\cos((i-j)\alpha)$ are positive, $g_{ii}=1$, and
$g_{ij}A_iA_j\subset\DotSet(P)$. Since $g_{i0}=c_i$ for $1\le i<D$,
the multiplicative rank of the $g_{ij}$ is at least $\rho$, and
Lemma~\ref{lem:rank-cost} with $T=\DotSet(P)$ gives
$(\rho+2)h\le2|\DotSet(P)|$, that is,
$|\DotSet(P)|\ge h+\rho h/2$. With the bound for $\rho$ this is the
second assertion of the theorem.
\end{proof}

\subsection*{Use of artificial intelligence}
The initial ideas and the research direction are due to the author.
The finite-place construction and the two-budget strategy adapt the
mechanism of the Lean proof \cite{signedlaminar} of Erd\H{o}s
problem~126, found by a language model in the FrontierMath Erd\H{o}s
project \cite{AB}. The majority of the technical work was carried out
by large language model agents under the author's direction and
review, in sessions of OpenAI Codex and ChatGPT and of Anthropic
Claude Code: the agents were used in developing, simplifying, and
checking the arguments, and in preparing this manuscript. The scripts
that accompany this article test its statements on examples, in exact
arithmetic for Sections~\ref{sec:reduction}, \ref{sec:budgets}, and
\ref{sec:finite} and by simulation for Section~\ref{sec:grid}; they
are not a formal verification. The five theorems of the introduction
have been formalized in Lean~4 over \texttt{mathlib}. There
Theorem~\ref{thm:main} assumes the Szemer\'edi--Trotter theorem
\cite{ST} and Freiman's lemma \cite[Lemma 5.13]{TV},
Theorem~\ref{thm:integer} assumes Freiman's lemma, and
Theorem~\ref{thm:equal} assumes Dobrowolski's theorem \cite{Dob} and,
for its statement on dot products, Freiman's lemma, since
\texttt{mathlib} contains none of the three. The examples and the remarks other
than Remark~\ref{rem:rational} are not formalized. The author takes full responsibility for the
correctness and integrity of this article. Sources, check scripts, and
the formalization are available at
\url{https://github.com/Lzp88/dot-product-three-quarters}.

\end{document}